\documentclass[12pt,reqno]{amsart}
\usepackage[T1]{fontenc}
\usepackage{lmodern,amsmath,amssymb,booktabs,graphicx,microtype}
\usepackage[margin=.90in,headheight=16pt]{geometry}
\usepackage[hidelinks,bookmarksnumbered]{hyperref}
\hypersetup{pdftitle={Coprime automorphisms and the Fitting height of a finite soluble group},pdfauthor={Alexandre Turull and Yong Yang}}
\newtheorem{theorem}{Theorem}[section]
\newtheorem{lemma}[theorem]{Lemma}
\newtheorem{proposition}[theorem]{Proposition}

\newtheorem*{mainthm}{Main Theorem}
\newcommand{\step}[1]{\par\addvspace{.6\baselineskip}\noindent\textbf{#1.}\enspace\ignorespaces}
\numberwithin{equation}{section}

\newcommand{\reg}{\operatorname{reg}}
\newcommand{\Irr}{\operatorname{Irr}}
\newcommand{\Sp}{\operatorname{Sp}}

\title[Coprime automorphisms and Fitting height]{Coprime automorphisms and the Fitting height of a finite soluble group}
\author{Alexandre Turull}
\address{Department of Mathematics, University of Florida, Gainesville, FL, USA}
\email{turull@ufl.edu}
\author{Yong Yang}
\address{Department of Mathematics, Texas State University, 601 University Drive, San Marcos, TX 78666, USA}
\email{yang@txstate.edu}
\date{Research draft for independent verification, December 21, 2026}
\begin{document}
\begin{abstract}

Let $A$ act coprimely on a finite soluble group $G$ with $C_G(A)=1$. We prove that the Fitting height of $G$ is at most the length of a longest subgroup chain in $A$. More generally, for every subgroup $B$ of $A$, the Fitting height of $G/[B,G]$ is at most the length of a longest chain from $B$ to $A$.

\end{abstract}
\subjclass[2020]{Primary 20D10, 20D45; Secondary 20C15}
\keywords{Coprime action, Fitting height, extraspecial groups, regular character}
\maketitle
\tableofcontents
\section{Introduction}

How long can the Fitting series of a soluble group be if a group of automorphisms of coprime order has no common nonidentity fixed point? We give a bound in terms of chains of subgroups of the automorphism group. The same argument bounds the Fitting height of the largest quotient on which a prescribed subgroup acts trivially.

All groups are finite. For a soluble group $G$, let $F_0(G)=1$ and $F_{i+1}(G)/F_i(G)=F(G/F_i(G))$, where $F(G)$ is the Fitting subgroup. The least $h$ with $F_h(G)=G$ is the \emph{Fitting height} $h(G)$. For $B\le A$, let $\ell(A:B)$ be the maximum number of strict inclusions in a chain of subgroups from $B$ to $A$, and write $\ell(A)=\ell(A:1)$. If $A$ acts on $G$, write $[B,G]=\langle g^{-1}b(g):g\in G,\ b\in B\rangle$. This subgroup is normal in $G$ since
$x^{-1}(g^{-1}b(g))x=((gx)^{-1}b(gx))(x^{-1}b(x))^{-1}$.

\begin{mainthm}
Let $A$ act on a soluble group $G$ with $(|A|,|G|)=1$ and $C_G(A)=1$. Then
\[
             h(G/[B,G])\le\ell(A:B)\qquad(B\le A).
\]
In particular $h(G)\le\ell(A)$.
\end{mainthm}

Taking $B=1$ gives the bound in \cite[Problem~16.99]{Kourovka}. More generally, if $\bigcap_{a\in A}[B,G]^a=1$, then $G$ embeds in a direct product of copies of $G/[B,G]$, so $h(G)\le\ell(A:B)$. This recovers the conclusion of \cite[Theorem~4.2]{Turull97} without the regular-orbit hypotheses.

\step{Earlier results}
An action of $A$ on $G$ is called fixed-point-free here if $C_G(A)=1$. Thompson \cite{Thompson59} proved that a group admitting a fixed-point-free automorphism of prime order is nilpotent. For cyclic $A$ acting coprimely and fixed-point-freely, the work of Hoffman, Shult, Gross and Berger \cite{Hoffman,Shult,Gross,Berger73} gives the sharp bound $h(G)\le\Omega(|A|)$, where $\Omega(n)$ counts prime factors with multiplicity.

A quantitative study of the structure of soluble groups under coprime action was undertaken by Thompson \cite{Thompson} in 1964. His conjecture on Fitting heights and Carter subgroups \cite[p.~267]{Thompson} was settled by Dade \cite[Theorem~8.5]{Dade}. If $G$ and $A$ are soluble and $A$ acts coprimely and fixed-point-freely on $G$, the original bound $h(G)\le 5^n$, where $n=\Omega(|A|)$, was improved by Kurzweil to $4n$ and by Turull to $2n$ (see \cite[Problem~5.30]{Kourovka}). In fact, Turull \cite{Turull84} proved the more general inequality
\[
 h(G)\le 2\ell(A)+h(C_G(A))
\]
without assuming $C_G(A)=1$, and the bound is best possible when $h(C_G(A))>0$.

The conjectured bound $h(G)\le\Omega(|A|)$ was listed by Mazurov in 1976 in the Kourovka Notebook \cite[Problem~5.30]{Kourovka}. Berger \cite{Berger73} proved the bound when $A$ is nilpotent and has no subgroup isomorphic to the wreath product $C_p\wr C_p$ for any prime $p$, and Bailey \cite{Bailey} extended this result to nilpotent groups whose proper subgroups have this property. Feldman \cite{Feldman} considered Frobenius groups with cyclic kernel and complement of prime order under additional restrictions on the primes involved. These results were further extended in the study of supersolvable groups of automorphisms \cite{Turull83}.

For arbitrary $A$ the subgroup-chain bound was considered in \cite{TurullGeneric,Turull86,Turull97} and listed by Turull in 2006 as Problem~16.99 in \cite{Kourovka}. The problem assumes a faithful action. Passing to $A/C_A(G)$ leaves the fixed points unchanged and cannot increase the chain length. Multiplication of indices gives $\ell(A)\le\Omega(|A|)$, with equality for soluble $A$ by a composition series. The inequality can be strict. For instance $A_6$ has no subgroup of prime index, since the index would be at most five and simplicity would give an embedding in $S_5$.

The generic theorem of Turull \cite{TurullGeneric} shows that, for every finite group $A$, there is a finite set of primes depending on $A$ such that the conjectured bound holds whenever no prime in that set divides $|G|$. Moreover, for every $A$ there are examples attaining $h(G)=\ell(A)$. Another approach uses regular orbits on elementary abelian sections. If $B$ acts on such a section $V$, the condition is that $C_B(v)=C_B(V)$ for some $v\in V$. The results of \cite{Turull86,Turull97} establish the bound under hypotheses of this kind, with the latter paper requiring regular orbits on fewer sections.

Khukhro and Shumyatsky \cite{KS} obtained bounds for the generalized Fitting height and the nonsoluble length under coprime action in terms of the corresponding invariants of the fixed-point subgroup and the order of the automorphism group. The latter height bound assumes that $A$ is soluble. In the absence of the coprimeness hypothesis, Ercan and G\"ulo\u{g}lu proposed the bound $h(G)\le2\Omega(|A|)$ when $A$ is cyclic, $C_G(A)=1$ and $G$ has odd order. Their subsequent corrigendum identifies gaps in the proof and leaves this bound open \cite{EG}.

\step{Outline of the proof}
Section~\ref{sec:tower} reduces the Main Theorem to Proposition~\ref{prop:descent}. In a tower of $h(G)$ prime-power sections, we start with a vector on the last level all of whose translates are fixed by $B$. Moving back one or two levels at a time, we gain at least one step in a subgroup chain for each level crossed. The deduction immediately following the proposition explains why we must allow every translate by earlier sections.

There are two places where linear characters enter. A linear character occurring in the given vector gives the one-level inequality directly. Otherwise a central character determines a symplectic space in Section~\ref{sec:symp}. If the preceding section has a linear constituent on this space, Section~\ref{sec:linear} gives the two-level inequality using the results of Sections~\ref{sec:orbits} and~\ref{sec:orthogonal}.

When all constituents on the symplectic space are nonlinear, Section~\ref{sec:tensor} relates vector stabilizers to regular characters. The argument then depends on the prime $q$ of the preceding section. For odd $q$, Sections~\ref{sec:prime}--\ref{sec:higher} prove the one-level inequality. They use the freedom to choose a translate before estimating multiplicities. For $q=2$, Sections~\ref{sec:two}--\ref{sec:small} complete the proof of Proposition~\ref{prop:descent} assuming Theorem~\ref{thm:local}. Section~\ref{sec:estimates} proves that theorem independently.

If $A$ is nonsoluble, $|A|$ is even by \cite{FT}. Then $|G|$ is odd, so the proof in this case ends with Section~\ref{sec:higher}.

\subsection{Notation and preliminaries}\label{sec:prelim}
For a set of primes $\pi$, write $O_\pi(H)$ for the largest normal subgroup of a group $H$ whose order has all its prime divisors in $\pi$. For a positive integer $r$, a group of order prime to $r$ is called an $r'$-group, and $x_{r'}$ denotes the largest divisor of an integer $x>0$ prime to $r$. The notation $t^b\parallel x$ means that $t^b$ is the full $t$-part of $x$, for a prime $t$. If $(a,r)=1$, then $\operatorname{ord}_r(a)$ denotes the multiplicative order of $a$ modulo $r$.

All actions are on the left. Write $B_x$ for the stabilizer of $x$ in $B$, using the setwise stabilizer if $x$ is a subset. For a module $V$ write $V^B=C_V(B)$. For $g$ acting linearly on $V$, write $C_V(g)$ for its fixed space and $\operatorname{rank}_V(g-1)=\dim V-\dim C_V(g)$. We identify the dual of an elementary abelian $r$-group with its group of linear characters by choosing a primitive $r$-th root of unity. We say that an irreducible character \emph{occurs in} a vector if the projection of the vector onto the corresponding isotypic component over a splitting field is nonzero.

By an \emph{absolute constituent} we mean an irreducible constituent over an algebraic closure. A constituent is called linear if its degree is one. When an abelian group acts on a module over a splitting field, its isotypic components are called weight spaces. If the prime field is $\mathbb F_p$, then field Frobenius is the automorphism $\alpha\mapsto\alpha^p$ of $\overline{\mathbb F}_p$.

For a group $H$, let $\operatorname{reg}_H$ denote its ordinary regular character. We say that an ordinary character $\omega$ of $H$ contains $k$ regular characters if $\omega-k\operatorname{reg}_H$ is zero or a character, equivalently if $\langle\omega,\rho\rangle_H\ge k\rho(1)$ for all $\rho\in\operatorname{Irr}(H)$. A regular orbit is an orbit with trivial point stabilizers. For representations in characteristic prime to the group order we use the usual correspondence with ordinary representations, with compatible choices of roots of unity.

Suppose $P\rtimes B$ acts on a set on which $P$ is transitive, with $P$ soluble and $(|P|,|B|)=1$. A point stabilizer maps onto $B$ with normal Hall kernel. By Schur--Zassenhaus it contains a complement conjugate to $B$ by an element of $P$. Thus $B$ fixes a point. Applied to a $B$-invariant section $H/K$, this gives
\[
                    C_{H/K}(B)=C_H(B)K/K.
\]
Consequently $C_G(A)=1$ passes to every $A$-invariant section of $G$ and, by complete reducibility, to the dual of every elementary abelian such section.

\begin{lemma}\label{lem:abelian}
If $B$ acts coprimely on an abelian group $Q$, then for each $H\le B$ the numbers of elements of $Q$ and of $\operatorname{Irr}(Q)$ with stabilizer exactly $H$ are equal.
\end{lemma}
\begin{proof}
The $H$-fixed characters are the characters of $Q/[Q,H]$. Their number is $|C_Q(H)|$ since $Q=C_Q(H)\times[Q,H]$. Subtracting the counts for larger stabilizers proves the assertion by descending induction.
\end{proof}

\begin{lemma}\label{lem:linear}
Let $B$ act coprimely on an $r$-group $P$, and let $P\rtimes B$ act on a set containing $v$. If $\theta$ is a linear character of $P$ with $P_v\le\ker\theta$, there is a $w\in Pv$ such that
\[
             B_w\le B_{P'w}\le B_\theta.
\]
If $v$ belongs to a $P\rtimes B$-module $V$ in characteristic different from $r$ and $\theta$ occurs in $v$, the kernel hypothesis holds. In that case $V^B=0$ implies $B_w<B_\theta$.
\end{lemma}
\begin{proof}
Let $I=B_{Pv}$ and choose $v_0\in Pv$ fixed by $I$. The stabilizer $P_{v_0}$ is conjugate to $P_v$, so $N=P'P_{v_0}$ is $I$-invariant and lies in $\ker\theta$. The $P'$-orbits in $Pv$ correspond $I$-equivariantly to the elements of $P/N$ by $P'xv_0\mapsto xN$. By Lemma~\ref{lem:abelian} choose such an orbit with $I$-stabilizer $I_\theta$. Its full stabilizer in $B$ lies in $I$, proving the inclusions.

In the module case, $P_v$ fixes the nonzero $\theta$-component of $v$, and that component stays nonzero under translation by $P$. If $B_w=B_\theta$, the $\theta$-component of $w$ is fixed by $B_\theta$. Summing its translates over $B/B_\theta$ gives a nonzero fixed vector, since the summands lie in distinct isotypic components.
\end{proof}

The same orbit sum shows that if $V^B=0$, each isotypic component has zero fixed space under its stabilizer in $B$. This observation also applies after extending scalars.

\section{An invariant Fitting tower}\label{sec:tower}

Assume the hypotheses of the Main Theorem and write $h=h(G)$. For $h\ge2$ we use a tower with one section in each Fitting factor. Our tower is a variation of the one used in \cite{Turull84} and in other papers. We describe its properties first and give the construction after the deduction of the Main Theorem.

\subsection{The tower and its actions}
We choose $A$-invariant sections $P_i=S_i/T_i$ of $G$ for $1\le i\le h$, where each $P_i$ is a nontrivial $p_i$-group and $p_i\ne p_{i+1}$ for $1\le i<h$. For $j<i$ the group $S_j$ normalizes $S_i$ and $T_i$, and $T_j$ centralizes $P_{j+1}$. Thus $P_j$ acts on $P_{j+1}$, and the action on $P_k$ for $k>j+1$ is that of $S_j$. Write
\[
          W_i=P_i/\Phi(P_i),\qquad J_i=S_1\cdots S_{i-1},\qquad J_1=1 .
\]
We require the following four properties.
\begin{enumerate}
\item Each $P_i$ is $A$-isomorphic to a subgroup of $F_{h-i+1}(G)/F_{h-i}(G)$, and $P_1$ is elementary abelian.
\item Each $W_i$ is irreducible under $J_i\rtimes A$. For $i>1$,
\[
 [P_i,S_{i-1}]=P_i,\quad [\Phi(P_i),S_{i-1}]=1,\quad C_{W_i}(S_{i-1})=0.
\]
\item Each $P_i$ is elementary abelian or has $P_i'=\Phi(P_i)=Z(P_i)$ elementary abelian. Its exponent divides $p_i$ for $p_i$ odd and four for $p_i=2$.
\item $S_h=P_h\le F(G)$ and $T_h=1$.
\end{enumerate}

\subsection{Stabilizers on the dual modules}

For $K\le A$ define $\ell_A(K)=\ell(A)-\ell(A:K)$. Thus $\ell_A(1)=0$, $\ell_A(A)=\ell(A)$, and if $K<H\le A$ then
\[
                 \ell_A(H)-\ell_A(K)\ge\ell(H:K)\ge1
\]
by concatenating chains. In particular, equality with one forces $K$ to be maximal in $H$.

For $0\ne v\in W_i^*$, taken over the prime field, define
\[
                 t_i(v)=\min_{y\in J_i}\ell_A(A_{yv}).
\]
Equivalently,
\[
       \ell(A)-t_i(v)=\max_{y\in J_i}\ell(A:A_{yv}).
\]
Thus $t_i$ is constant on each $J_i$-orbit, even though $J_i$ need not normalize $A$. A small value of $t_i$ means that some translate has a long chain from its stabilizer to $A$.

\begin{proposition}\label{prop:descent}
Let $1\le i<h$ and $0\ne v\in W_{i+1}^*$. Then either
\begin{equation}\label{eq:one}
              t_i(m)\ge t_{i+1}(v)+1
              \quad\text{for some }0\ne m\in W_i^*,
\end{equation}
or $i>1$ and
\begin{equation}\label{eq:two}
              t_{i-1}(\chi)\ge t_{i+1}(v)+2
              \quad\text{for some }0\ne\chi\in W_{i-1}^*.
\end{equation}
\end{proposition}

\begin{proof}[Deduction of the Main Theorem]
Let $D=[B,G]$ and $R=\bigcap_{a\in A}D^a$. The group $G/R$ embeds in the direct product of the conjugate quotients $G/D^a$ and maps onto $G/D$. Hence $h(G/R)=h(G/D)$. By coprimeness $C_{G/R}(A)=1$, and $[B,G/R]=D/R$. Replacing $G$ by $G/R$, we may assume $R=1$. Write $h=h(G)$ for the height after this reduction.

If $G=1$ the assertion is immediate. Otherwise $B<A$, since $A$ acts trivially on $G/[A,G]$ and coprimeness gives $C_{G/[A,G]}(A)=1$. This proves the result for $h=1$.

For $h\ge2$ take a tower with the stated properties.

Assuming Proposition~\ref{prop:descent}, we prove by induction on $i$ that $t_i(v)\le\ell(A)-i$ for every $0\ne v\in W_i^*$. Since $C_{W_1^*}(A)=0$, the assertion holds for $i=1$. For $0\ne v\in W_{i+1}^*$, the two alternatives give, respectively,
\[
 t_{i+1}(v)\le t_i(m)-1\le\ell(A)-(i+1)
 \quad\text{or}\quad
 t_{i+1}(v)\le t_{i-1}(\chi)-2\le\ell(A)-(i+1).
\]

Thus $\max_{y\in J_i}\ell(A:A_{yv})\ge i$ for every nonzero $v\in W_i^*$.

Since $P_h$ is a nontrivial $A$-invariant subgroup of $G$, containment in $D$ would imply $P_h\le R=1$. Thus $P_h\cap D$ has proper image in $W_h$ by the Frattini property. Choose $0\ne v\in W_h^*$ annihilating this image. The group $J_h$ normalizes both $P_h$ and $D$, so every $J_h$-translate of $v$ annihilates the same image. Since $[B,P_h]\le P_h\cap D$, we obtain $B\le A_{yv}$ for all $y\in J_h$. Consequently
\[
          h\le\max_{y\in J_h}\ell(A:A_{yv})\le\ell(A:B).\qedhere
\]
\end{proof}

\subsection{Construction of the tower}
We first show that each prime-power section can be followed by a section belonging to a different prime. Let $Y$ be soluble, $F=F(Y)$ and $R=O_{s'}(F)$ for a prime $s$. If $M/F=O_s(Y/F)$, then $C_M(R)\cap F=O_s(F)\times Z(R)$. Thus $Z(R)$ is a central Hall $s'$-subgroup of $C_M(R)$, so $C_M(R)$ is nilpotent. Normality in $Y$ gives $C_M(R)\le F$. Consequently every nontrivial $s$-subgroup of $F(Y/F)$ acts nontrivially on $D/\Phi(D)$ for some $D=O_p(F)$ with $p\ne s$. Otherwise an $s$-element lifting a nonidentity element of that subgroup would centralize $R$ by the Frattini automorphism theorem.

Choose $P_1$ to be an irreducible $A$-submodule of the elements of order dividing $p_1$ in the center of a nontrivial Sylow $p_1$-subgroup of $G/F_{h-1}(G)$. Suppose that $i<h$ and the last term chosen is a subgroup $P_i\le F(Y/F)$, where $Y=G/F_{h-i-1}(G)$ and $F=F(Y)$. Choose $D=O_p(F)$ as above with $s=p_i$ and let $E=O_{p'}(F)$.

In $Y/E$ the inverse image of $P_i$ has normal Hall subgroup $D$, identified with its image. Choose an $A$-invariant complement $Q$ to $D$. Indeed, let $M_1$ denote this inverse image in $Y/E$. By Schur--Zassenhaus a complement to $D$ in $M_1\rtimes A$ exists. Its intersection with $D\rtimes A$ is a complement to $D$ there, hence conjugate to $A$ by an element of $D$. After conjugating, intersect the complement with $M_1$ to obtain $Q$. By conjugacy of complements the inverse image $N$ of $N_{Y/E}(Q)$ in $Y$ maps onto $N_{Y/F}(P_i)$.
Let $f:Y\to Y/F$ be the quotient map. For $j<i$, denote the pair already chosen in $Y/F$ by $(\bar S_j,\bar T_j)$ and define
\[
 S_j=N\cap f^{-1}(\bar S_j),\qquad T_j=N\cap f^{-1}(\bar T_j).
\]
Since $\bar S_j$ normalizes $P_i$, these subgroups map onto $\bar S_j$ and $\bar T_j$, respectively. The kernel $N\cap F$ lies in both, so the induced isomorphisms preserve the sections and the conjugation actions between them. Let $S_i$ be the preimage of $Q$ in $Y$ and let $T_i=E$. The isomorphism $Q\to P_i$ respects the action of $N$, and $E$ centralizes $D$.

Choose $P=P_{i+1}\le D$ minimal among the subgroups invariant under $A$ and the lifted terms on which $Q$ acts nontrivially. The groups under which $P$ is invariant normalize the image of $Q$, so $[P,Q,Q]=[P,Q]$ gives $[P,Q]=P$ by minimality. Every proper invariant subgroup, in particular $\Phi(P)$, is centralized by $Q$. Thus
\[
 [P/\Phi(P),Q]=P/\Phi(P).
\]
Coprime complete reducibility gives $C_{P/\Phi(P)}(Q)=0$. If this module had a nonzero proper invariant subspace, its inverse image in $P$ would be a proper invariant subgroup centralized by $Q$, a contradiction. Hence $P/\Phi(P)$ is irreducible.

Since $[\Phi(P),Q]=1$ and $[\Phi(P),P]\le\Phi(P)$, the Three Subgroups Lemma gives $[P,\Phi(P)]=[[P,Q],\Phi(P)]=1$. Thus $[x,y]^p=[x^p,y]=1$ for $x,y\in P$. Let $X=P/P'$. Since $[X,Q]=X$, we have $[X^p,Q]=[X,Q]^p=X^p$. But $Q$ centralizes $X^p$ as a section of $\Phi(P)$. Therefore $X^p=1$ and $\Phi(P)=P'$. Irreducibility now gives either $Z(P)=P$ or $Z(P)=\Phi(P)$. For odd $p$ the map $x\mapsto x^p$ from $P$ to $\Phi(P)$ is a homomorphism by the class-two power formula. It is trivial since $[P,Q]=P$ and $Q$ centralizes its image. For $p=2$ we already have $x^4=1$. At the last step $Y=G$, so we take $S_h=P_h\le F(G)$ and $T_h=1$.

\subsection{Linear characters occurring in a vector}

Fix $i$ and $v$ as in Proposition~\ref{prop:descent}, and write $P=P_i$ and $W=W_i$. If a linear $P$-character $m$ occurs in $v$, it is nontrivial since $C_{W_{i+1}^*}(P)=0$. It belongs to $W^*$ since $P'=\Phi(P)$. For every $y\in J_i$ the character $ym$ occurs in $yv$. As $C_{W_{i+1}^*}(A)=0$, Lemma~\ref{lem:linear} gives $x\in P$ with $A_{xyv}<A_{ym}$. Choose $y\in J_i$ with $\ell_A(A_{ym})=t_i(m)$. Since $J_{i+1}=S_iJ_i$, this proves \eqref{eq:one}.

Call $(i,v)$ \emph{exceptional} if \eqref{eq:one} fails. Then $P$ is nonabelian, $i>1$, and every irreducible $P$-character occurring in $v$ is nonlinear. Let $Z=Z(P)=P'$, and choose a character $\mu$ of $Z$ occurring in $v$. We have $\mu\ne1$ since $P/Z$ is abelian.

\begin{lemma}\label{lem:joint}
For every $u\in W^*$ vanishing on the image of $P_v$ and every $y\in J_i$, there exists $x\in P$ such that
\begin{equation}\label{eq:joint}
                   A_{xyv}\le A_{yu}\cap A_{y\mu}.
\end{equation}
\end{lemma}
\begin{proof}
Apply Lemma~\ref{lem:linear} to the vector $yv$ and the linear character of $P$ obtained by inflating $yu$ from $P/\Phi(P)$. It gives $w\in P(yv)$ with $A_{Zw}\le A_{yu}$. Since $Z$ is central in $P$, the character $y\mu$ also occurs in $w$. Apply the same lemma to $Z$ and $w$ to obtain $w'\in Zw$ with $A_{w'}\le A_{y\mu}$. Every element of $A_{w'}$ preserves $Zw$, as required.
\end{proof}

\section{Central characters and symplectic spaces}\label{sec:symp}

We now consider a nonlinear constituent of $P_i$. Its central character gives an alternating form, and the quotient by the radical determines the extraspecial group used in the character estimates.

Let $P=P_i$ be nonabelian and let $\mu$ be a nontrivial character of $Z=Z(P)$. Write $W=W_i$, $p=p_i$ and $q=p_{i-1}$. Identify the $p$-th roots of unity with the additive group of $\mathbb F_p$. Since $\Phi(P)=Z$, identify $W$ with $P/Z$ and write $\bar x=xZ$. Define
\[
 f_\mu(\bar x,\bar y)=\mu([x,y]),\qquad
 R_\mu=\operatorname{rad} f_\mu,\qquad E_\mu=W/R_\mu .
\]
The map $f_\mu$ is a nonzero alternating bilinear form since $P'=Z$ and $\mu\ne1$. It identifies the symplectic space $E_\mu$ with the annihilator of $R_\mu$ in $W^*$. This identification respects the action of
\[
                     \Gamma=(J_i\rtimes A)_\mu.
\]
If $y\in J_i$ and $\nu=y\mu$, then $y$ carries $E_\mu$ isometrically to $E_\nu$ and $y^{-1}A_\nu y\le\Gamma$.

Let $Q$ be the image of $S_{i-1}$ on $W$. This is a quotient of $P_{i-1}$ and is normal in the image of $J_i\rtimes A$ on $W$. Since $S_{i-1}$ centralizes $Z$, the group $Q$ acts on $E_\mu$, and $C_{E_\mu}(Q)=0$ by coprimeness and $C_W(Q)=0$. We distinguish two cases according as a linear $Q$-character occurs on $E_\mu$ or all the irreducible constituents are nonlinear.

A subspace $U$ of a symplectic space $E$ is \emph{coisotropic} if $U^\perp\le U$. If $U^\perp=U$, we call $U$ a \emph{Lagrangian}. Suppose $U$ is coisotropic and $D\le\operatorname{Sp}(E)$ has order prime to the characteristic. If $D$ fixes $U$ pointwise, then it also fixes $E/U\cong(U^\perp)^*$ pointwise and hence fixes $E$ pointwise by complete reducibility. If $L$ is nondegenerate and $\pi:E\to L$ is orthogonal projection, then $(\pi U)^\perp=U^\perp\cap L$ in $L$. Thus $\pi U$ is again coisotropic.

\subsection{Extraspecial sections}
For $i<h$, let $B\le A_\mu$ and let $L$ be a nonzero nondegenerate $Q\rtimes B$-invariant subspace of $E_\mu$. Lift $L$ to a $Q\rtimes B$-invariant subspace of $W$ by Maschke's theorem. The preimage of this lift in $P$, modulo $\ker\mu$, is an extraspecial group $T$ with
\[
                 Z(T)=Z/\ker\mu,\qquad T/Z(T)\cong L.
\]
Indeed the commutator form on $L$ is nondegenerate. The action of $P_{i-1}$ on $P$ factors through $Q$ by the Frattini automorphism theorem. Moreover, the action of $Q\rtimes B$ on $T$ factors through its action on $L$, since the automorphisms fixing the center and the central quotient pointwise embed in $\operatorname{Hom}(L,Z(T))$, a $p$-group.

Let $M$ be the $\mu$-space in $W_{i+1}^*$ after extension to a splitting field. It is a $T\rtimes B$-module. If $K=C_B(L)$, then $K$ centralizes $T$, so $M^K$ is a $T\rtimes(B/K)$-module. The characteristic $p_{i+1}$ is prime to $p|B|$, and hence to $|T\rtimes(B/K)|$. The usual Brauer lift in nonmodular characteristic preserves the multiplicity of the trivial constituent upon restriction to every subgroup. We may therefore pass to ordinary representations without changing fixed-space dimensions. The crucial point in each application will be to prove that $M^K\ne0$.

\subsection{Character extensions and their values}\label{sec:extensions}
Let $T$ be any extraspecial $p$-group, let $E=T/Z(T)$, and let a $p'$-group $D$ act on $T$ fixing $Z(T)$ pointwise. For each faithful linear character of $Z(T)$ there is a unique irreducible complex $T$-module $U$ above it. Indeed, conjugation by a suitable element multiplies the matrix of any noncentral element by a nontrivial scalar. The character therefore vanishes off the center, and orthogonality gives uniqueness and $d=\dim U=|E|^{1/2}$.

There is a unique extension of $U$ to $T\rtimes D$ with determinant one on $D$. For each $g\in D$ choose an intertwining operator $U_g$ on $U$ with determinant one and write $U_gU_h=c(g,h)U_{gh}$. Then $c(g,h)^d=1$. The cocycle identity gives, for $b(g)=\prod_{x\in D}c(g,x)$,
\[
                   b(g)b(h)=c(g,h)^{|D|}b(gh).
\]
Choose $a$ with $a|D|\equiv1\pmod d$. Since $b(g)^d=1$, replacing $U_g$ by $b(g)^{-a}U_g$ preserves determinant one. The displayed identity shows that the new cocycle is trivial. Two extensions differ by a linear character of $D$. The determinant condition forces its order to divide $d$, while its order also divides $|D|$. Since $(d,|D|)=1$, the character is trivial, proving uniqueness.

Every ordinary $T\rtimes D$-module $M_0$ with the prescribed central character has the form
\[
                  U\otimes \operatorname{Hom}_T(U,M_0),
\]
where $D$ acts on the second factor by conjugation. In particular, if $M_0\ne0$ and $U|_D$ contains a regular module, then $M_0^D\ne0$, since tensoring the regular module with a module of dimension $b$ gives $b$ regular summands. The same conclusion holds if $U|_D$ contains every irreducible $D$-module. Indeed, choose any irreducible constituent of the nonzero multiplicity module. Its dual occurs in $U|_D$, so their tensor product contains the trivial module. Both assertions are unchanged by a linear twist.

Write $\omega$ for the character of the extension on $D$. Matrices representing the cosets of $Z(T)$ form an orthogonal basis of $\operatorname{End}(U)$ since the character of $U$ vanishes off $Z(T)$. Conjugation by $U_g$ permutes their lines, with multipliers of absolute value one. Taking the trace gives
\begin{equation}\label{eq:trace}
                 |\omega(g)|^2\le |C_E(g)|.
\end{equation}
In fact equality holds here. To see this directly, let $s=|g|$ and suppose that $xZ(T)$ is fixed. Then $x^{-1}x^g=z\in Z(T)$. Since $g$ fixes $Z(T)$ pointwise, iteration gives $z^s=1$. The orders of $g$ and $Z(T)$ are coprime, so $z=1$ and $x$ itself is fixed. Hence every fixed line contributes $1$ to the trace. We retain the inequality in the estimates below, since the same endomorphism argument gives the inequality even for intertwiners of order not prime to $p$.

In particular, $U|_D$ contains $k$ regular modules if
\begin{equation}\label{eq:criterion}
            \sum_{1\ne g\in D}p^{\dim C_E(g)/2}+k|D|\le p^{\dim E/2},
\end{equation}
by taking the inner product with each irreducible character $\rho$ of $D$ and using $|\rho(g)|\le\rho(1)$.

\step{Cyclic actions}
Suppose $D$ is cyclic of order $s>1$ and $C_E(g)=0$ for every $1\ne g\in D$. Only the line spanned by the identity matrix is fixed, so $|\omega(g)|=1$ for $g\ne1$. If $a_\lambda$ denotes the multiplicity of $\lambda\in\operatorname{Irr}(D)$, then, summing over unordered pairs,
\[
 \sum_{\{\lambda,\tau\}}(a_\lambda-a_\tau)^2
     =s\sum_\lambda a_\lambda^2-d^2=s-1 .
\]
If two multiplicities differed by at least two, the pair of characters with these multiplicities would contribute at least four. Each of the other $s-2$ multiplicities would contribute at least two through its two pairs with these multiplicities. This would give a sum greater than $s-1$. The multiplicities therefore take two consecutive values. If the larger occurs $j$ times, then $1\le j<s$ and $j(s-j)=s-1$. Let $\delta=\det(\operatorname{reg}_D)$, which is trivial for odd $s$ and is the unique character of order two for even $s$. In the determinant-one extension we obtain
\begin{equation}\label{eq:cyclic}
 \omega=b\operatorname{reg}_D+\varepsilon\delta^b,\qquad
 \varepsilon\in\{1,-1\},\qquad d=bs+\varepsilon .
\end{equation}
Indeed $j=1$ or $s-1$, so $\omega=b\operatorname{reg}_D+\varepsilon\lambda$ for a linear character $\lambda$. Taking determinants gives $\lambda^\varepsilon\delta^b=1$, hence $\lambda=\delta^b$. In particular at most one character is missing. For $s=2$, both choices of $\varepsilon$ in \eqref{eq:cyclic} give the same character, with $b=(d-\varepsilon)/2$.

\step{Orthogonal sums}
The inverse images in $T$ of mutually orthogonal nondegenerate summands of $E$ commute and have their center in common. Their irreducible modules above the same central character give $U$ by taking their tensor product, since the degrees multiply to $d$. If $D$ preserves each summand, the tensor product of the determinant-one extensions again has determinant one on $D$.

\step{Larger symplectic operator groups}
For odd $p$, suppose that $D$ acts faithfully on $E$ and $D\le D^*\le\operatorname{Sp}(E)$ with $p\nmid |D^*|$. The determinant-one character for $D$ can be obtained by restriction from $D^*$, even when $T$ has exponent $p^2$. Indeed, the law $x\circ y=xy[x,y]^{-1/2}$, with $[x,y]=x^{-1}y^{-1}xy$, makes the underlying set of $T$ an abelian group, by bilinearity of the commutator. Let $\tau_0$ be any extension of the prescribed central character to this abelian group. If $p^c$ is its exponent, choose $a$ with $a|D|\equiv1\pmod {p^c}$ and define
\[
                  \tau=\left(\prod_{g\in D}\tau_0^g\right)^a .
\]
Then $\tau$ is $D$-invariant and still restricts to the prescribed central character. If $\rho$ is the irreducible representation of $T$, the matrices $U_{\bar x}=\rho(x)/\tau(x)$ depend only on $\bar x=xZ(T)$ and satisfy
\[
 U_{\bar x}U_{\bar y}=\mu([x,y]^{1/2})U_{\overline{xy}},
\]
where $\mu$ is the central character. Identifying $Z(T)$ with $\mathbb F_p$, they define the irreducible representation of the exponent-$p$ extraspecial group on $E\times\mathbb F_p$ with multiplication $(v,a)(w,b)=(v+w,a+b+f(v,w)/2)$, where $f$ is the commutator form. Its center-preserving automorphisms include $\operatorname{Sp}(E)$. The original determinant-one $D$-operators are intertwiners for this action because $\tau$ is $D$-invariant. The determinant-one extension over $D^*$ restricts to the same operators on $D$ by uniqueness. Finally, a regular $D^*$-module restricts to $[D^*:D]$ regular $D$-modules. Thus any lower bound for the number of regular summands for $D^*$ also holds for the original $D$-module.

\section{Linear groups with maximal vector stabilizers}\label{sec:orbits}

In the proof of Proposition~\ref{prop:twosteps}, a failure of the two-level inequality would make every nonzero vector stabilizer maximal in a certain linear group. The next lemma describes the resulting module.

\begin{lemma}\label{lem:linearorbit}
Let a finite group $F$ act faithfully, linearly and coprimely on a nonzero finite $\mathbb F_p$-space $X$. Suppose $F_x$ is maximal in $F$ for every $0\ne x\in X$. If $|F|$ is composite, then $X$ is irreducible of odd dimension, $X\not\cong X^*$, and the stabilizers of nonzero vectors generate $F$.
\end{lemma}

\begin{proof}
If $X=Y\oplus Z$ with both summands nonzero and invariant, then for $0\ne y\in Y$ and $0\ne z\in Z$,
\[
F_{y+z}=F_y\cap F_z.
\]
Maximality makes all three stabilizers equal. Varying $y,z$ and using faithfulness gives $F_y=1$, so $|F|$ is prime.

Assume henceforth that $|F|$ is composite. Then $X$ is irreducible by complete reducibility. The stabilizers cannot all coincide, since their intersection is trivial. Two distinct ones generate $F$ by maximality. If $|F|$ is even, then $p$ is odd and an involution negates some $0\ne x\in X$. The stabilizer of $\{x,-x\}$ properly contains $F_x$, hence equals $F$. Thus the line $\langle x\rangle$ is $F$-invariant, so irreducibility gives $X=\langle x\rangle$. Faithfulness and the action on $\{x,-x\}$ then give $|F|=2$, a contradiction.

Thus $F$ has odd order and is soluble by \cite{FT}. Let $N$ be a minimal normal subgroup of $F$. It is elementary abelian and $C_X(N)=0$. For every $0\ne x\in X$ maximality gives $F=NF_x$. Since $N$ is abelian, $N_x$ fixes $Nx=Fx$ pointwise, so $N_x=1$ by irreducibility and faithfulness. Every absolute weight of $N$ is faithful, since scalar extension preserves fixed dimensions. Thus $N$ is cyclic of prime order $s$. Fix $0\ne x\in X$.

Let $H=F_x$ and $t=|H|$. Then $F=N\rtimes H$ and $t>1$. An element of $C_H(N)$ fixes $N\cdot x$ pointwise, and hence fixes $X$, so $C_H(N)=1$. Thus $H$ embeds in $\operatorname{Aut}(N)\cong C_{s-1}$. In particular $H$ is cyclic, $t\mid s-1$, and $H$ acts freely on the nontrivial characters of $N$.

The group $H$ is self-normalizing. Indeed, if $N_F(H)>H$, maximality of $H$ gives $N_F(H)=F$. Then $H\trianglelefteq F$, so $[N,H]\le N\cap H=1$, contrary to $C_H(N)=1$ and $H\ne1$. The preceding argument applied to any $0\ne y\in X$ shows that $F_y$ is a complement to $N$. Schur--Zassenhaus makes it conjugate to $H$. Hence the nonzero fixed spaces of the $s$ conjugates of $H$ cover $X\setminus\{0\}$. They are disjoint: a nonzero vector fixed by two distinct conjugates would be fixed by the group they generate, namely $F$, whereas $C_X(F)=0$.

Let $e=\dim C_X(H)$. Over a splitting field, each irreducible constituent of $X$ is induced from a nontrivial linear character of $N$, since its inertia group is $N$. It has degree $t$, and its restriction to $H$ is regular. Thus each absolute constituent contributes one dimension to $C_X(H)$, proving $\dim X=et$. Counting the preceding partition now gives
\[
s=\frac{p^{et}-1}{p^e-1}.
\]
If $e$ were even, writing $a=p^{e/2}$ would factor $s$ as
$((a^t-1)/(a-1))((a^t+1)/(a+1))$, with both factors integers greater than one since $t$ is odd. This contradicts the primality of $s$, so $e$ is odd. The order of $F$ is odd, and hence so is $t$. Therefore $\dim X=et$ is odd. Self-duality would pair the nontrivial $N$-weights with their distinct inverses, contrary to odd dimension.
\end{proof}

\section{Regular constituents and orthogonal decompositions}\label{sec:orthogonal}

Let $T$ be extraspecial of order $p^{1+2d}$, $d>0$, with commutator space $E=T/Z(T)$. A $p'$-group $D$ acts on $T$ fixing its center. Fix a faithful linear character of $Z(T)$ and let $W$ be the ordinary irreducible $T$-module above it. By an extension we mean an extension of $W$ to $T\rtimes D$. Any two differ by a linear character on $D$, so the existence of a regular summand on restriction to $D$ is independent of this choice.

\begin{lemma}\label{lem:cyclicnormalizer}
Suppose $D$ acts faithfully on $E$ and normalizes a subgroup $R\le\operatorname{Aut}(T)$ of prime order $q$, where $q\nmid p|D|$. Assume $R$ fixes $Z(T)$ and $C_E(R)=0$. If $K=C_D(R)$ is trivial or has prime order and $C_E(k)=0$ for $1\ne k\in K$, then an extension restricted to $D$ contains a regular module and a nonzero complement.
\end{lemma}
\begin{proof}
The group $R\rtimes D$ has order prime to $p$ and fixes $Z(T)$, so Section~\ref{sec:symp} gives an extension of $W$ over $R\rtimes D$. Let $H=R\times K$. This group is cyclic because $R$ and $K$ commute and have coprime orders. Moreover, every nonidentity element $x=rk$ of $H$ acts fixed-point-freely on $E$. If $r\ne1$, some power of $x$ equals $r$, so $C_E(x)\le C_E(r)=0$. If $r=1$, this follows from the hypothesis on $K$.

The cyclic calculation in Section~\ref{sec:symp} shows that at most one linear character of $H$ is absent from $W|_H$. This remains true for the extension chosen above, since changing an extension only permutes the characters by a linear twist. Suppose first that $q>2$. The characters of $H$ lying over the $q-1$ nontrivial characters of $R$ form $q-1$ disjoint sets, each indexed by $\operatorname{Irr}(K)$. Since at most one character of $H$ is absent, some nontrivial $\lambda\in\operatorname{Irr}(R)$ occurs together with every character of $K$. Thus the $\lambda$-weight space contains a regular $K$-summand. Also
\[
                         D_\lambda=C_D(R)=K,
\]
because $\lambda$ is faithful and $D$ normalizes $R$. The distinct $D$-conjugates of this summand lie in distinct $R$-weight spaces. Their direct sum is therefore
\[
             \operatorname{Ind}_K^D(\mathbb C K)\cong\mathbb C D.
\]

If $q=2$, then $\operatorname{Aut}(R)=1$, so $D=K$. Each character of $K$ has two extensions to $R\times K$. At most one character of the latter group is absent. Hence every character of $K$ occurs in $W|_K$, and $W|_D$ again contains a regular summand.

Since the action is semisimple, write $W|_D\cong\mathbb C D\oplus U$. If $U=0$, then $|D|=\dim W=p^d$, which is impossible because $d>0$ and $p\nmid |D|$. Thus $U\ne0$.
\end{proof}

\begin{lemma}\label{lem:distinguished}
Suppose $D$ permutes an orthogonal decomposition of $E$ into nonzero nondegenerate spaces. Let $S$ be the setwise stabilizer in $D$ of a summand $E_1$, and let $T_1$ be the inverse image of $E_1$ under $T\to E$. If an extension of the corresponding irreducible $T_1$-module over $S$ contains a regular $S$-module, then an extension of $W$ restricted to $D$ contains a regular $D$-module.
\end{lemma}
\begin{proof}
For each summand $E_j$ in the orbit of $E_1$, choose $g_j\in D$ with $g_jE_1=E_j$, taking $g_1=1$. Use $g_j$ to identify the irreducible module of the inverse image $T_j$ with that of $T_1$. For $b\in D$ let $bj$ be the index satisfying $bE_j=E_{bj}$. The action of $b$ from the $j$th tensor factor to the $bj$th factor is given by the operator representing $g_{bj}^{-1}bg_j\in S$. These operators give an action of $D$ on the tensor product, since
\[
 (g_{bcj}^{-1}bg_{cj})(g_{cj}^{-1}cg_j)=g_{bcj}^{-1}bcg_j\qquad(b,c\in D).
\]
It is compatible with the action of $T$ by the central product description in Section~\ref{sec:symp}. On each other orbit choose an extension for a representative summand and use the same construction. We have therefore constructed an extension of $W$ to $T\rtimes D$. It is enough to find a regular summand in this extension, since every other extension differs from it by a linear character of $D$.

Since $E_1\ne0$ is nondegenerate, the local irreducible module has degree $p^a$ for some $a>0$. As $p\nmid |S|$, its regular summand is proper. Write the first factor as $\mathbb C S\oplus U$, where $U\ne0$ is an $S$-module, and use the chosen identifications to obtain the corresponding decomposition on every factor in its $D$-orbit. The full tensor product is the direct sum obtained by choosing either the regular summand or the complementary summand in each of these factors.

Choose a pure tensor whose first factor is the identity basis vector of $\mathbb C S$, whose other factors in this orbit are nonzero vectors in the corresponding copies of $U$, and whose remaining factors are arbitrary nonzero vectors. Its $S$-translates are linearly independent because their first coordinates are distinct regular basis vectors. A translate by $b\in D$ has its unique regular coordinate in the factor corresponding to $bE_1$. Hence translates belonging to distinct left cosets of $S$ lie in distinct summands of the preceding direct-sum decomposition. All $D$-translates are therefore linearly independent, and their span is a regular $D$-module.
\end{proof}

\section{Linear constituents and vector stabilizers}\label{sec:linear}

\begin{proposition}\label{prop:twosteps}
In the tower of Section~\ref{sec:tower}, suppose $1<i<h$ and $P=P_i$ is nonabelian. Let $0\ne v\in W_{i+1}^*$, and let $\mu$ be a nontrivial character of $Z=Z(P)$ occurring in $v$. If a nontrivial linear character $\chi$ of $P_{i-1}$ occurs on $E_\mu$ over a splitting field, regard it as an element of $W_{i-1}^*$ via $P_{i-1}'=\Phi(P_{i-1})$. Then
\[
t_{i-1}(\chi)\ge t_{i+1}(v)+2.
\]
\end{proposition}

\begin{proof}
Write $p=p_i$, $q=p_{i-1}$ and
\[
t=t_{i+1}(v),\qquad H=A_\chi,\qquad B=A_\mu,\qquad K=B_\chi=B\cap H.
\]

It suffices to prove $\ell_A(H)\ge t+2$ and apply the same argument to every translate of $\chi$. Suppose instead that $\ell_A(H)\le t+1$. Then any proper subgroup $D$ of $H$ with $\ell_A(D)\ge t$ is maximal in $H$ and satisfies $\ell_A(D)=t$. We shall obtain such lower bounds from the orbit of $v$, then use the resulting stabilizer equalities to construct a nonzero fixed vector.

\step{The symplectic summands}
Let $\mathcal L$ be the $B$-orbit of the line $\langle\chi\rangle$ in $W_{i-1}^*$. For each line $j\in\mathcal L$ let $E_j$ be the sum of all isotypic components in $E_\mu$ corresponding to the nontrivial characters in $j$. This sum is defined over $\mathbb F_p$. Write $E_\chi=E_{\langle\chi\rangle}$. These spaces are nondegenerate and orthogonal since the form is $P_{i-1}$-invariant and the labels are closed under duality and field Frobenius. Write
\[
E=\mathop{\perp}_{j\in\mathcal L} E_j .
\]
In this proof we replace $Q$ by its image on $E$. It is elementary abelian because all these characters are linear of order $q$. We regard $\chi$ as a character of $Q$ with the same stabilizer $K$ in $B$.

Apply Section~\ref{sec:symp} to $E$ and $B$. This gives an extraspecial section $T$ with central quotient $E$ and an action of $Q\rtimes B$ on $T$. The Sylow $q$-subgroups of $S_{i-1}$ form a transitive $S_{i-1}$-set. By coprimeness choose a $B$-invariant one, denoted by $R$. It maps onto $P_{i-1}$ and hence onto $Q$.

Let $M$ be the $\mu$-space of $W_{i+1}^*$ after scalar extension. Since $P_{i-1}$ centralizes $Z$, the action of $R$ on $W_{i+1}^*$ preserves $M$. Thus $M$ is a module for $(T\rtimes R)\rtimes B$, although the kernel of $R$ on $E$ may act nontrivially on $M$. The orbit sum on distinct central weights gives $M^B=0$.

\step{Stabilizer inequalities}
Let $v_\mu$ be the nonzero projection of $v$ onto $M$ and let $I$ be the setwise stabilizer in $B$ of $TRv_\mu$. The coprime action observation in Section~\ref{sec:prelim} gives an $I$-fixed vector $v_0$ in this orbit. Since $M^B=0$, we have $I<B$. For every $w\in TRv_\mu$ we have
\[
t\le \ell_A(B_w).
\]
Indeed, choose a translate of $v$ by an element of $S_iS_{i-1}$ whose $\mu$-component is $w$. Lemma~\ref{lem:linear} applied to $Z$ gives a further translate by $Z$ whose $A$-stabilizer is contained in $B$. This stabilizer fixes $w$, since $Z$ acts by scalars on $M$ and $B$ preserves that space. The resulting vector is a translate within $J_{i+1}$, proving the inequality.

Let $R_0$ be the setwise stabilizer of $T v_0$ in $R$, and let $Q_0$ be its image in $Q$. Denote the image of the point stabilizer $T_{v_0}$ in $E$ by $D_0$. The subspace $D_0$ is totally isotropic by the faithful central character. Both $D_0$ and $U=D_0^\perp$ are $I$- and $Q_0$-invariant. Indeed elements of $R_0$ conjugate the stabilizer of $v_0$ in $T$ to one of its inner conjugates, which have identical image in $E$. In particular $U$ is coisotropic.

Choose an $I$-invariant complement $Q_1$ to $Q_0$ in $Q$. In additive notation decompose $\chi=\lambda+\delta$ on $Q=Q_0\oplus Q_1$, where $\lambda$ vanishes on $Q_1$ and $\delta$ vanishes on $Q_0$. Write
\[
F=I_\delta,\qquad J=I\cap H=F_\lambda .
\]
For every $u\in U$ we claim
\begin{equation}\label{eq:first}
t\le \ell_A(F_u).
\end{equation}
Let $\varphi:R\to Q/Q_0$ be the natural map. The character $\delta$ of $Q/Q_0$ has stabilizer $F$ in $I$. By Lemma~\ref{lem:abelian} there is a point of $Q/Q_0$ with the same stabilizer. By coprime lifting, choose an $F$-fixed representative $r\in R$ of this point. If $b\in B$ preserves $rTv_0$, then $b$ preserves $TRv_\mu$, so $b\in I$ and $b$ fixes $v_0$. Consequently
\[
 r^{-1}b(r)\in R_0\le\ker\varphi,\qquad b\in I_{\varphi(r)}=F.
\]
Conversely, $F$ preserves $rTv_0$. Thus $B_{rTv_0}=F$, without any assumption of normality on $R_0$.

The dual of $E/D_0$ is $U$ by the symplectic form. Choose a point in $E/D_0$ with $F$-stabilizer $F_u$ by Lemma~\ref{lem:abelian} and lift it to $x\in T$. An element of $B$ fixing $r x v_0$ preserves the orbit $rTv_0$, hence belongs to $F$. It centralizes $r$ by the choice of $r$, so fixes $xv_0$. As $v_0$ is $I$-fixed and $F\le I$, it preserves the chosen point of $E/D_0$. Thus $t\le\ell_A(B_{rxv_0})\le\ell_A(F_u)$, proving \eqref{eq:first}.

If $\lambda=0$, let $L=E$. Otherwise let $L$ be the sum of the $Q_0$-weight spaces of $E$ corresponding to the nontrivial powers of $\lambda|_{Q_0}$. In the latter case $L$ is nondegenerate since these characters are closed under inversion. Let $U_*=U\cap L$ in both cases. Then $E_\chi\le L$ and $U_*$ is coisotropic in $L$. Indeed $E$ is an orthogonal sum over the $Q_0$-character lines and the fixed space, and $U$ is the direct sum of its intersections with these spaces by $Q_0$-invariance. This decomposition is permuted by $F$.

For all $0\ne m\in U_*$,
\begin{equation}\label{eq:second}
t\le \ell_A(J_m).
\end{equation}
This follows from \eqref{eq:first} when $\lambda=0$. Suppose $\lambda\ne0$. The setwise stabilizer in $F$ of $Q_0m$ preserves $\langle\lambda\rangle$ since all characters occurring in $m$ are nontrivial multiples of $\lambda|_{Q_0}$. The quotient $Q_0/\ker(\lambda|_{Q_0})$ of order $q$ acts regularly on that orbit since each of these characters has kernel $\ker(\lambda|_{Q_0})$. The setwise stabilizer fixes a vector $m_0$ of this orbit by coprime action. Choose $m'\in Q_0m$ with $m'\ne m_0$. For this vector, an element of $F_{m'}$ preserves the orbit and fixes $m_0$, so acts trivially on the order-$q$ quotient. It belongs to $J$ and fixes $m$. Conversely $J_m$ fixes the whole orbit. Thus $F_{m'}=J_m$, giving \eqref{eq:second}.

\step{The centralizer of $E_\chi$}
Recall that $\ell_A(H)\le t+1$ by assumption. Write $N=C_B(E_\chi)$. Then $N\le K$, since $\chi$ occurs on $E_\chi$.
Whenever $H\le B$ we have $C_{E_\chi}(H)=0$. In fact the equivariant lift to $P/Z$ of any nonzero fixed vector would have a nonzero $H$-fixed projection to the component belonging to a character $\chi^a$, $q\nmid a$. The sum of its translates over $A/H$ would be nonzero since the summands belong to distinct isotypic components, contradicting $C_{P/Z}(A)=0$.

If $J<H$, then \eqref{eq:second} gives $\ell_A(J)=t$ and $J_m=J$ for every $0\ne m\in U_*$. Thus $J$ centralizes $L$ by coisotropy and coprimeness. Hence
\[
J\le N\le K\le H.
\]
As $J$ is maximal in $H$ and $N=H$ would imply $H\le B$ and $C_{E_\chi}(H)=E_\chi$, $N=J$. If $K>N$, then $K=H$. In this case $N$ is normal in $H$ and is also a maximal subgroup of $H$. Thus $H/N$ has no nontrivial proper subgroup and has prime order. Consequently either $K=N$, or $K/N$ has prime order and $C_{E_\chi}(K/N)=0$.

In the case $J=H$, let $X$ be the orthogonal projection of $U_*$ onto $E_\chi$. This is a nonzero coisotropic subspace of $E_\chi$. Indeed its perpendicular there is $E_\chi\cap U_*^\perp$, which is contained in $X$. The space $X$ is invariant under $H$ and $Q_0$. For every $0\ne x\in X$, lifting to $m\in U_*$ and using \eqref{eq:second} gives
\[
t\le\ell_A(H_m)\le \ell_A(H_x)<\ell_A(H)\le t+1.
\]
Thus $H_m=H_x$ and $\ell_A(H_x)=t$ for every lift of a nonzero $x$. In particular $H_x$ fixes the kernel of $U_*\to X$ pointwise by varying the lift. Each $H_x$ is maximal in $H$.

By coisotropy, $C_H(X)=C_H(E_\chi)=N$. Thus the action of $H/N$ on $X$ satisfies Lemma~\ref{lem:linearorbit}, since $H_x/N$ is maximal in $H/N$ for each nonzero $x$.

\step{The other summands}
We next prove that $J_m$ centralizes $L^\perp$ in $E$ whenever $0\ne m\in U_*$ and $\ell_A(J_m)=t$. This is immediate for $\lambda=0$. Otherwise take $m'\in Q_0m$ as in the proof of \eqref{eq:second}, with $F_{m'}=J_m$.

Let $L'\ne L$ be any other summand in the orthogonal decomposition for $Q_0$, including its fixed space if nonzero. For $u\in U\cap L'$ outside $Fm'$, an element of $F$ fixing $m'+u$ must fix $m'$. Indeed it permutes the summands and cannot exchange the two components. Thus
\[
             F_{m'+u}\le F_{m'}=J_m .
\]
By \eqref{eq:first} this is equality, so $J_m$ fixes $u$.

If $Fm'$ meets $L'$, the intersection is a single orbit of the setwise stabilizer of $L'$ in $F$ on $U\cap L'$. Here $L'$ is a translate of $L$. Hence the number of nonzero vectors of $U\cap L'$ is divisible by $q$, since the order-$q$ image of $Q_0$ acts freely on them. The orbit has order prime to $q$, and therefore misses a nonzero vector. Write $Y=U\cap L'$ and $\mathcal O=Fm'\cap L'$. Then $Y_0=\langle Y\setminus\mathcal O\rangle$ is nonzero. If $Y_0<Y$, then $Y\setminus Y_0$ is a nonempty invariant subset of $\mathcal O$, so $|\mathcal O|=|Y|-|Y_0|$ is divisible by $p$, a contradiction. Hence $J_m$ fixes $Y$ pointwise, as it also does when $Fm'\cap L'$ is empty. The subspace $U\cap L'$ is nonzero and coisotropic in $L'$. Since $J_m$ permutes the summands and centralizes this intersection, it stabilizes $L'$ and hence centralizes $L'$ by coprimeness. This proves the claim.

\step{The regular summand}
In both cases $N$ centralizes $E$. If $J<H$, this follows from $N=J=J_m$, the action on $L$ and the preceding claim. If $J=H$, then $N\le H_x=H_m$ for every lift $m$ of $0\ne x\in X$. Such lifts span $U_*$, so coisotropy gives the assertion on $L$, and the claim gives it on $L^\perp$.

Consequently $N=C_B(E)\le I$ and $M^N\ne0$ by the chosen $v_0$. Suppose now that $J<H$ or $|H/N|$ is prime. Then $K/N$ is trivial or has prime order with zero fixed space on $E_\chi$. Since $N$ centralizes $T$, we obtain from $M^N$ a nonzero ordinary $T\rtimes (B/N)$-module over the given central character with zero $B/N$-fixed space, by Section~\ref{sec:symp}. We pass to ordinary characteristic only for the restriction to $T\rtimes B$, since the characteristic of $M$ may divide $|R|$.

Let $D=B/N$ and let $S$ be the stabilizer in $D$ of $E_\chi$. It acts faithfully on $E_\chi$ because its pointwise stabilizer in $B$ is $N$. On the inverse image of $E_\chi$ in $T$, the image of $Q$ is
\[
                         R_\chi=Q/\ker\chi\cong C_q.
\]
Indeed $\ker\chi$ acts trivially on $E_\chi$ and on the center. The kernel of the action on the center and central quotient of an extraspecial group is a $p$-group, whereas $Q$ is a $q$-group. Hence $\ker\chi$ acts trivially on this inverse image, and no larger subgroup of $Q$ does so.

The group $S$ normalizes $R_\chi$, and $C_{E_\chi}(R_\chi)=0$ because $E_\chi$ is the sum of the nontrivial $R_\chi$-weight spaces. Moreover,
\[
                         C_S(R_\chi)=K/N.
\]
Indeed an element of $S$ centralizes $R_\chi$ precisely when it fixes the faithful character induced by $\chi$. The hypotheses obtained above say that $K/N$ is trivial or has prime order and acts fixed-point-freely on $E_\chi$. Also $q\nmid p|S|$. Thus Lemma~\ref{lem:cyclicnormalizer} gives a regular $S$-summand with nonzero complement on the factor belonging to $E_\chi$.

The spaces $E_j$ form the $D$-invariant orthogonal decomposition used in Lemma~\ref{lem:distinguished}, whose setwise stabilizer of $E_\chi$ is $S$. That lemma gives a regular $D$-summand in the extension for $T$. The nonzero module $M^N$ is the tensor product of this irreducible extension with a nonzero multiplicity module. Tensoring a regular module with any nonzero module has a nonzero fixed vector, contradicting $(M^N)^D=M^B=0$.

\step{The case where $|H/N|$ is composite}
It remains to consider $J=K=H$ with $|H/N|$ composite. By Lemma~\ref{lem:linearorbit}, $X$ is irreducible of odd dimension and is not self-dual. Its perpendicular in $E_\chi$ is an $H$-submodule of $X$, nonzero since $\dim X$ is odd and $\dim E_\chi$ is even. Thus $X$ is a Lagrangian in $E_\chi$. In particular $X$ is perpendicular to $U_*$, so $X\le U_*$ by coisotropy. We obtain
\[
U_*=X\oplus (U_*\cap E_\chi^\perp).
\]
The groups $H_x$ for $0\ne x\in X$ generate $H$, since they contain $N$ and their images generate $H/N$. Applying the claim to lifts $m$ of $x$ shows that $H_x=J_m$ centralizes $L^\perp$. Each $H_x$ also fixes the kernel of the projection, namely the second summand above, which is coisotropic in $L\cap E_\chi^\perp$. Thus $H$ centralizes $E_\chi^\perp$ in $E$.

If $g\in B$ moves the line of $\chi$, then $E_{g\chi}\le E_\chi^\perp$. Hence $H$ centralizes $E_{g\chi}$ and therefore fixes the occurring character $g\chi$. Thus
\[
 H\le B_{g\chi}=gHg^{-1}.
\]
Equality follows by order. Yet $gHg^{-1}$ acts on $E_{g\chi}$ as $H$ acts on $E_\chi$, and this action is nontrivial because $H/N\ne1$. This contradiction shows that $E=E_\chi$.

Consequently $Q$ is cyclic of order $q$, and $H=C_B(Q)\le I$. In particular $M^H\ne0$ and $M^B=0$. Pass to the ordinary $T\rtimes B$-module $V$ as before, retaining these two fixed-space conditions. Let $W$ be the irreducible $T$-module over the prescribed central character, extended over $Q\rtimes B$ as in Section~\ref{sec:symp}. In
\[
V\cong W\otimes\operatorname{Hom}_T(W,V)
\]
let $B$ act on the second factor by conjugation and $Q$ act trivially there. This defines an action of $Q$ compatible with the given $B$-action, independently of the original action of $R$.

We have $[V^H,Q]=0$. Otherwise a nontrivial $Q$-weight in $V^H$ would give a nonzero $B$-fixed orbit sum since its inertia in $B$ is exactly $H$. As $E/X\cong X^*\not\cong X$, the copy of $X$ in $E$ is unique. Hence $Q$ preserves $X$ since it centralizes $H$. Let $P_0$ be its abelian inverse image in $T$. Multiplication by the characters of $X$ acts freely and transitively on the extensions of the prescribed central character to $P_0$. Coprimeness gives a $Q$-fixed extension $\eta_0$, unique since $C_X(Q)=0$. The group $H$ fixes $\eta_0$.

Every $Q$-invariant $H$-orbit of extensions contains a $Q$-fixed point, since its size is prime to $q$. Thus $\{\eta_0\}$ is the only such orbit. If a vector in $V^H$ has a nonzero component on any other $H$-orbit, its projection to that whole orbit is $H$-fixed and moved by $Q$, a contradiction. Choose a nonzero vector of $V^H$, necessarily of weight $\eta_0$. The pairing of $E/X$ with $X$ makes $T$ transitive on extensions. For $\eta\ne\eta_0$, the coset of elements carrying $\eta_0$ to $\eta$ is $H_\eta$-invariant. By coprime lifting it has a representative centralizing $H_\eta$. This sends the chosen vector to a nonzero $H_\eta$-fixed vector of weight $\eta$. Summing its distinct weight translates over $H/H_\eta$ contradicts the fact that every $H$-fixed vector belongs to the $\eta_0$-weight space.

We have proved $\ell_A(A_\chi)\ge t+2$. For $y\in J_{i-1}$, the character $y\mu$ occurs in $yv$ and $y\chi$ occurs on $E_{y\mu}$. Since $t_{i+1}(yv)=t$, the same inequality holds for $A_{y\chi}$. Taking the minimum over $y$ gives
\[
t_{i-1}(\chi)\ge t_{i+1}(v)+2.\qedhere
\]
\end{proof}

\section{Regular characters and rational summands}\label{sec:tensor}
We turn to the remaining case of Proposition~\ref{prop:descent}. Suppose that $(i,v)$ is exceptional and that every absolute $Q$-constituent on $E_\mu$ is nonlinear. Our aim is to obtain contradictory conclusions about the same character. An orthogonal decomposition will give a regular summand, whereas a suitable projection of a vector will rule one out.

\subsection{From one summand to an orthogonal sum}
Let $T$ be an extraspecial $p$-group with central quotient $V$, and let a $p'$-group $D$ act faithfully on $V$ through an action on $T$ fixing its center. Let $\omega$ be the determinant-one extension character on $D$ associated with a faithful central character.

A coloring of a set is \emph{distinguishing} for a permutation group if only the identity preserves each color class.

\begin{lemma}\label{lem:colors}
Suppose $D$ permutes an orthogonal decomposition of $V$ into nonzero nondegenerate spaces $V_j$. Let $D_j$ be the group induced on $V_j$ by its setwise stabilizer in $D$. Let $k$ be a prime not dividing $|D|$. If the irreducible module associated with each $V_j$, extended to its operator group $D_j$, contains $k$ regular $D_j$-summands, then $\omega$ contains $k$ copies of $\operatorname{reg}_D$.
\end{lemma}
\begin{proof}
Let $P$ be the permutation group induced on the summands. By \cite[Corollary~2.4]{HP} there is a distinguishing coloring $f$ with colors in $\mathbb F_k$. The $k$ colorings $f+c$ are inequivalent under $P$, since $gf=f+c$ implies $|g|c=0$.

Let $K_j$ be the kernel of the setwise stabilizer on $V_j$. It fixes the center and the central quotient of the inverse image of $V_j$ in $T$. The kernel of the action on the center and central quotient is a $p$-group, whereas $K_j$ is a $p'$-group, so $K_j$ centralizes this inverse image. It therefore acts by scalars on the corresponding irreducible module. The determinant-one extension has $p$-power degree, and hence that scalar is one. Thus the local action factors through $D_j$.

Use the tensor construction of Lemma~\ref{lem:distinguished}, choosing a basis on one summand of each orbit and using the corresponding basis on every translate. In the irreducible module associated with each summand, index $k$ regular summands by the colors and choose the regular basis in each. A pure tensor of basis vectors with a distinguishing coloring has trivial stabilizer. Indeed its stabilizer fixes every summand, then every chosen basis vector, and therefore acts trivially on $V$. The orbit of the tensor consists of distinct basis elements and spans a regular module. Distinct orbits of colorings give independent regular summands. A linear twist preserves the conclusion.
\end{proof}

\subsection{Fixed spaces and orthogonal projections}
Let $\Delta$ be the image of $P_v$ in $E_\mu$. It is totally isotropic, since $\mu$ kills $[P_v,P_v]$. For a nonzero nondegenerate $\Gamma$-invariant subspace $L$ of $E_\mu$ let $\pi:E_\mu\to L$ be orthogonal projection and write
\[
                        U=\pi(\Delta^\perp).
\]
Thus $U$ is coisotropic in $L$ and is nonzero. For $0\ne m\in L\le W_i^*$ choose $y\in J_i$ with $\ell_A(A_{ym})=t_i(m)$. Write
\[
       \nu=y\mu,\qquad B=A_\nu,\qquad K=C_B(yL),\qquad D=B/K.
\]
Via $y$ we regard $D$ as acting on $L$ by the image of $y^{-1}By\le\Gamma$. In particular $D$ normalizes the image of $Q$ on $L$ and has order prime to $pq$.

\begin{lemma}\label{lem:project}
If $z\in U$ satisfies $D_z\le D_m$, then $D_z=D_m$. In this case there is an extraspecial group $T$ with central quotient $L$ on which $D$ acts as above, fixing $Z(T)$, and a nonzero ordinary $T\rtimes D$-module $M_0$ with faithful scalar central character and $M_0^D=0$. In particular the extension for this central character contains no regular $D$-module.
\end{lemma}
\begin{proof}
Choose $u\in\Delta^\perp$ with $\pi u=z$. Viewed in $W_i^*$, the functional $u$ vanishes on the image of $P_v$. The projection $y\pi y^{-1}$ commutes with $B$, and $B_{yz}$ and $B_{ym}$ are the inverse images of $D_z$ and $D_m$ in $B$. By \eqref{eq:joint} there is $x\in P$ with
\[
                  A_{xyv}\le B_{yu}\le B_{yz}\le B_{ym}\le A_{ym}.
\]
By the choice of $y$ and the failure of \eqref{eq:one}, we have
\[
 t_{i+1}(v)\le\ell_A(A_{xyv})\le\ell_A(A_{ym})=t_i(m)\le t_{i+1}(v).
\]
Since a proper inclusion strictly increases $\ell_A$, all the stabilizers in the preceding chain coincide.

In particular $K\le B_{ym}=A_{xyv}$. Since $K\le B$, it fixes the nonzero $\nu$-component of $xyv$. Let $M$ be the $\nu$-weight space in $W_{i+1}^*$ over a splitting field. Then $M^B=0$ by Section~\ref{sec:prelim}, whereas $M^K\ne0$. Apply the construction of Section~\ref{sec:symp} to $yL\le E_\nu$ and $B$. It applies since $y$ normalizes the image of $Q$ on $W_i$. The ordinary module $M_0$ corresponding to $M^K$ is nonzero and, since fixed-space dimensions are preserved,
\[
             \dim M_0^D=\dim (M^K)^{B/K}=\dim M^B=0.
\]
After identifying $yL$ with $L$ via $y$, this gives the asserted module. If the extension contained a regular $D$-module, then the tensor product argument in Section~\ref{sec:extensions} would give $M_0^D\ne0$, a contradiction.
\end{proof}

In particular, the lemma applies with $z=m$ whenever $0\ne m\in U$. In Section~\ref{sec:small} we will also use it for a vector $m$ in a single summand of $L$.

\subsection{Orthogonal decomposition}
Assume now that all the absolute $Q$-constituents of $E_\mu$ are nonlinear. Consider the orbits of these isotypic spaces under field Frobenius and duality. The sum for each orbit is defined over $\mathbb F_p$ and is nondegenerate, since only mutually dual constituents can pair. We call these sums the rational summands. They are permuted by $\Gamma$, which normalizes the image of $Q$.

Take the sum of one $\Gamma$-orbit of rational summands and choose $m=z\ne0$ in the projection of $\Delta^\perp$ onto this sum. Lemma~\ref{lem:project} gives an extension without a regular summand. Thus by Lemma~\ref{lem:colors} at least one rational summand affords fewer than $k=\min(p,q)$ regular modules for the group induced by its stabilizer. The degree and multiplicity of the absolute constituents are constant on the orbit. We shall use this observation whenever we can estimate multiplicities uniformly for every such stabilizer.

For odd $q$ we shall also use a different choice of $m$. For any prescribed $0\ne m\in W_i^*$ choose $y\in J_i$ with $\ell_A(A_{ym})=t_i(m)$. As \eqref{eq:one} fails, we have
\[
         \ell_A(A_{ym})\le t_{i+1}(v)\le\ell_A(A_{zv})\qquad(z\in J_{i+1}).
\]
Consequently no member of $\mathcal S=\{A_{zv}:z\in J_{i+1}\}$ is properly contained in $A_{ym}$. Replacing $v$ by $yv$ leaves $\mathcal S$ unchanged.

\section{Projection onto fixed spaces for odd primes}\label{sec:prime}
\begin{proposition}\label{prop:odd}
Let $1<i<h$ and let $0\ne v\in W_{i+1}^*$. Suppose $P_i$ is nonabelian and $\mu$ is a nontrivial character of $Z(P_i)$ occurring in $v$. If $q=p_{i-1}$ is odd and all absolute $P_{i-1}$-constituents of $E_\mu$ are nonlinear, then \eqref{eq:one} holds.
\end{proposition}

We argue by contradiction throughout Sections~\ref{sec:prime}--\ref{sec:higher}. Suppose that $(i,v)$ is exceptional. Write $p=p_i$, $P=P_i$, $E=E_\mu$ and take $Q=P_{i-1}$ itself, allowing a kernel on $E$.

Let $\theta$ be an absolute $Q$-constituent on $E$, and let $L$ be the rational summand corresponding to its orbit under Frobenius and duality. Since $\theta$ is nonlinear, $Q_0=Q/\ker\theta$ has cyclic center of order $q$ equal to its derived group. Thus $Q_0$ is extraspecial of exponent $q$, with $|Q_0|=q^{1+2a}$ and $d=\theta(1)=q^a$ for some $a\ge1$.

Let $e$ be least positive with $w=p^e\equiv\pm1\pmod q$. Let $b$ be the multiplicity of $\theta$ and write $W=w^b$. On $Q_0$ each faithful central character determines a unique nonlinear irreducible character. Frobenius and inversion generate an orbit of size $2e$ on these central characters, since the order of $p$ modulo $\{\pm1\}$ in $\mathbb F_q^\times$ is $e$. Thus $\dim L=2ebd$.

Denote the image of $P_v$ in $E$ by $\Delta$ and write $U=\Delta^\perp$. Thus $U$ is coisotropic, since $\mu$ kills $[P_v,P_v]$. Here $M$ denotes the $\mu$-space in $W_{i+1}^*$ over a splitting field and $M^{A_\mu}=0$ by the orbit sum.

Write $B=A_\mu$, let $B_L$ be the setwise stabilizer of $L$ in $B$, let $D$ be the group induced on $L$ by $B_L$, and let $C=C_D(Q_0)$. Thus $D$ normalizes $Q_0$ on $L$ and has order prime to $pq$. Whenever we translate the data, we form these groups anew.

\subsection{A projection in prime degree}
Suppose $d=q$, so $|Q_0|=q^3$. The next lemma gives a sufficient condition for $C$ to have a regular orbit on a fixed space of dimension $2eb$ after a suitable translation.

Choose $x\in Q_0\setminus Z(Q_0)$, write $F=C_L(x)$ and let $\pi$ denote orthogonal projection onto $F$. We have $\dim F=2eb$ by vanishing. Choose
\[
                         0\ne m\in\pi(U).
\]
This is possible by coisotropy. Choose $y\in J_i$ as at the end of Section~\ref{sec:tensor}. Replace $v,\mu,L,x,m$ and the associated spaces by their translates, retaining the same notation. Thus no member of $\mathcal S$ is properly contained in $A_m$. We form all stabilizers in $A$ after this replacement, since $y$ need not normalize $A$. The induced action on the preceding group is understood via its image on $W_i$, as in Section~\ref{sec:symp}. More explicitly, write $y=rs$ with $r\in S_{i-1}$ and $s\in J_{i-1}$. On $Q$ use the action of $s$ followed by the inner automorphism induced by $r$.

\begin{lemma}\label{lem:projection}
Suppose $(1-1/p)W^{q-2}>q^2$. Then $A_m=C_B(L)$ and $C_m=1$. Moreover the $\mu$-space $M$ of the original module has a nonzero vector fixed by $C_B(L)$.
\end{lemma}
\begin{proof}
Let $X$ be the projection of $U$ on $L$, and let $\chi$ be the nontrivial linear character of $Q_0$ given by commutation with $x$ followed by the central character of $\theta$. Inflate it to $Q$. Consider
\[
                   Z_m=\{z\in X:\pi z=m\}.
\]
It has at least $W^{q-2}$ elements, since $\dim X\ge ebq$ and $\dim F=2eb$. Call $z$ admissible if $(Q_0)_z\le\ker\chi$. There are exactly $q^2$ subgroups of order $q$ outside $\ker\chi$, by counting their generators. A generator of any one of them cycles the $q$ eigenspaces of $x$ on each absolute type, since its commutator with $x$ acts by a nonidentity scalar. Projection to the eigenvalue one is therefore injective on its fixed space. Each subgroup excludes at most one point of $Z_m$. By hypothesis more than $|Z_m|/p$ points remain, so they affinely span $Z_m$.

\step{Simultaneous stabilizers}
Fix an admissible $z$ and lift it to $u\in U$. Write $J=B_{Qu}$ for the setwise stabilizer. There exists $r\in Q$ with
\[
                       B_{ru}\le J\cap A_\theta\cap A_\chi .
\]
We prove the inclusion before passing to the faithful quotient. Let $Z=Q'$, let $\lambda$ be the central character of $\theta$ on $Z$, and let $R$ be the preimage of $Z(Q_0)$. Then $R=\{a\in Q:\lambda([a,Q])=1\}$. The scalar character $\eta$ of $\theta$ on $R$ determines $\theta$ by vanishing off $R$. We have $Q_u\le\ker\chi$ and $R\cap Q_u\le\ker\eta$, because $Q_u$ fixes $z\ne0$ and all types in $L$ have the same kernel.

Let $J_0=J_\lambda$. The group $J$ sends $Q_u$ to $Q$-conjugates, so acts on $Y=Q/(ZQ_u)$. The group $J_0$ preserves $R$ and $(R\cap Q_u)\ker\lambda$, since $[R,Q]\le\ker\lambda$. The extensions of $\lambda$ to $R$ trivial on $R\cap Q_u$ form a nonempty affine space containing $\eta$. Averaging gives a $J_0$-fixed extension $\eta_0$. Extend $\eta\eta_0^{-1}$ from the image of $R$ in $Y$ trivially on a $J_0$-invariant complement to obtain $\delta$. As $\chi$ kills $R$, we have
$(J_0)_{\chi\delta}=(J_0)_\chi\cap(J_0)_\eta$.
Indeed the restrictions of $\chi\delta$ to the two invariant summands of $Y$ recover $\delta$ and $\chi$ separately, and $\eta_0$ is $J_0$-invariant. Both characters are trivial on $Q_u$. By Lemma~\ref{lem:linear} there is $w\in Qu$ with $B_{Zw}\le B_{\chi\delta}$. Since $Z\cap Q_w=Z\cap Q_u\le\ker\lambda$, the same lemma applied to $Z$ gives $ru\in Zw$ with $B_{ru}\le B_\lambda$. Therefore
\[
 B_{ru}\le J_\lambda\cap B_{\chi\delta}
       =(J_0)_\chi\cap(J_0)_\eta\le J\cap A_\theta\cap A_\chi.
\]

An element of $J\cap A_\theta\cap A_\chi$ acts on $Q_0/Z(Q_0)$ through $\mathrm{SL}_2(q)$ and fixes a nonzero functional. The stabilizer of that functional is a $q$-group. The kernel on the central quotient is also a $q$-group. Thus every such element centralizes $Q_0$. It sends $z$ to $az$ for some $a\in Q_0$. As it commutes with $a$ and has $q'$-order, it fixes $z$, and hence $m$.

By Lemma~\ref{lem:joint} applied to a lift of $r$ there is a translate $v'$ of $v$ by $P$ and that lift such that
\[
             A_{v'}\le B_{ru}\le J\cap A_\theta\cap A_\chi\le A_m.
\]
Since $A_{v^\prime}\in\mathcal S$, the choice of $m$ makes every inclusion an equality. In particular $A_m$ preserves $Qu$ for every admissible lift and fixes each admissible $z$.

\step{The whole summand}
Write $H=A_m$. It centralizes $Q_0$ and fixes $X\cap F^\perp$ pointwise by affine spanning. Moreover $H$ preserves $X$. Indeed, the image of $P_{v'}$ in $E$ is $r\Delta$, since conjugation by $P$ is trivial on its Frattini quotient. Since $H\le B_\theta$, the projection to $L$ commutes with $H$ and $Q$. Hence $H$ preserves $rX$ and commutes with $r$ on $L$.

Let $a=\dim[F,H]$. The $q$ translates of $F$ by $Q_0$ are the fixed spaces of the central multiples of $x$. They form an orthogonal decomposition of $L$, since inverse joint weights of $x$ and $Z(Q_0)$ lie in the same translate. As $H$ centralizes $Q_0$, these spaces are isomorphic as $H$-modules. Therefore $\dim[L,H]=qa$. The projection of $X$ onto $[L,H]$ is coisotropic there and equals $[X,H]$ by averaging over $H$. But $[X,H]$ injects into $[F,H]$ under $\pi$, since the kernel on $X$ is fixed pointwise. Thus $qa/2\le a$, forcing $a=0$.

It follows that $H=C_B(L)$, since the reverse containment holds by $m\in L$. This gives $C_m=1$. Finally $H=A_{v'}$ fixes the nonzero $\mu$-component of $v'$, proving the assertion about $M$.
\end{proof}

\subsection{Prime degree at least five}\label{sec:largeprime}
Assume $q\ge5$. We have $w\ge q-1$ and $2e\le q-1$. The hypothesis of Lemma~\ref{lem:projection} holds already at $q=5$, since $(q-1)^{q-2}/2>q^2$ for $q\ge5$. Let $\omega$ be the character on $D$ of the determinant-one extension for $L$ and the central character prescribed by $\mu$, as in Section~\ref{sec:symp}. We use
\[
 \omega(1)=|L|^{1/2},\qquad
 |\omega(g)|=|C_L(g)|^{1/2}\quad(g\in D).
\]
By the character inner product, $\omega$ contains $k$ regular summands if $\omega(1)-\sum_{1\ne g\in D}|\omega(g)|\ge k|D|$.

\begin{proposition}\label{prop:big}
For the translate chosen above, $\omega$ contains at least $q$ copies of $\reg_D$.
\end{proposition}
\begin{proof}
Identify the $q$ translates of $F$ in the proof of Lemma~\ref{lem:projection} by powers of a second generator modulo $Z(Q_0)$. Then $C$ acts identically on the copies.

On $F$ there is an anti-isometry commuting with $C$. To see this, let $z$ generate $Z(Q_0)$. The algebra $\mathbb F_p[z]$ acting on $F$ is either $\mathbb F_{w^2}$ with adjoint the $w$-power automorphism or two copies of $\mathbb F_w$ with adjoint interchanging the factors. This follows from the Frobenius and inverse orbit of the central weights and $z^*=z^{-1}$. Choose $a$ with $a^*a=-1$ by norm surjectivity. Its graph in the first two copies of $F$ is a $C$-invariant Lagrangian, isomorphic to $F$. This argument includes $p=2$, where we can take $a=1$.

The group $C\times\langle z\rangle$ has a regular orbit on $F$. Indeed $C_m=1$, and $z$ acts freely off zero and has order coprime to $|C|$. Thus there are at least $q$ regular $C$-orbits. The abelian preimage of the Lagrangian has a $C$-invariant extension of the prescribed central character by coprimeness. All extensions occur by the commutator pairing, and they form a $C$-set isomorphic to $F^*\cong F$. Each regular orbit gives a regular module. Tensoring with the remaining $q-2$ factors gives at least $rW^{q-2}$ regular $C$-modules, where $r$ is the number of regular $C$-orbits on $F$.

Set $D_0=C_D(z)$, $j=[D:C]$, $P=(q^2-1)_{p'}$. Then $[D:D_0]\le2e$ and $D_0/C\le\mathrm{SL}_2(q)$ has order at most $P$. For $\rho\in\Irr(D)$ write $m(\rho)=\langle\omega,\rho\rangle_D/\rho(1)$. Separating the identity coset of $C$ in the inner product gives
\[
 j m(\rho)\ge rW^{q-2}-W^{(q+1)/2}-(P-2)W^{(q-1)/2}
                  -(2e-1)P W^{q/2}.
\]
Indeed, on an absolute degree-$q$ factor, an intertwiner for a nonidentity projection of order $s$ has largest eigenvalue multiplicity at most $\lfloor(q+s-1)/s\rfloor$. After lifting to characteristic zero and scaling to order $s$, every nonidentity power has absolute trace at most one by the endomorphism basis on $Q_0/Z(Q_0)$, and Fourier inversion gives the bound. It is at most $(q-1)/2$ for $s\ge3$. Only $-I$ can have order two. Tensoring with a multiplicity space does not increase the largest eigenvalue proportion. An element outside $D_0$ permutes the central weights without fixed points. Thus its fixed dimension is at most half of $\dim L$. The trace formula now gives the estimate. Each coset contributes at most its largest absolute trace after dividing the inner product sum by $|C|\rho(1)$. If there is no involution, replacing one smaller term by the involution bound only weakens the estimate. For $p=2$ one may omit the last term when $[D:D_0]=1$.

For $q\ge11$, even the coarser bound
\[
             jm(\rho)\ge W^{(q+1)/2}
                  \big(qW^{(q-5)/2}-(j-1)\big)
\]
suffices since $j<q^3$ and $W\ge q-1$. For $q=7$ divide the first bound by $W^4$. If $p$ is odd, then $W\ge13$ by parity and the result is at least
$7W-1-46/W-240/\sqrt W>1$.
If $p=2$, then $P=3$ and $W\ge8$, so $7W-1-1/W-15/\sqrt W>1$. In both cases $W^4>7j$.

For $q=5$ divide by $W^3$. If $p=2$, then $w=4$, $P=3$ and $D=D_0$, so $4-1/W>1$. Suppose $p$ is odd. If $b=1$, the group $C$ acts on the absolute types by scalars. Their orders divide $w-1$ or $w+1$ according as Frobenius to the power $e$ fixes or inverts the central weight. All scalar characters have the same kernel. Thus $C$ acts freely off zero and $|C|\le(W+1)/5$, since $5$ divides the relevant order and $5\nmid |C|$. Hence $r\ge5(W-1)$. The lower bound is at least
$5(W-1)-1-22/W-72/\sqrt W>1$ for $W\ge9$.
If $b\ge2$, it suffices to check
\[
                    4-(P-2)/W-(2e-1)P/\sqrt W>1.
\]
For $p=3$ take $P=8$, $e=2$, $W\ge81$. Otherwise take $P\le24$ and either $e=1$, $W\ge121$, or $e=2$, $W\ge7^4$. In all cases $W^3>5j$.
\end{proof}

Let $L^+$ be the sum of the distinct $B$-translates of $L$, and $N=C_B(L^+)$. Then $N\le C_B(L)$, so $M^N\ne0$ by Lemma~\ref{lem:projection}. Apply Lemma~\ref{lem:colors} with $q$ colors to the action on $L^+$. Proposition~\ref{prop:big} gives a regular summand for $B/N$ there. The construction in Section~\ref{sec:symp} now gives $M^B\ne0$, a contradiction. This proves \eqref{eq:one} in prime degree $q\ge5$.

\section{Constituents of degree three}\label{sec:three}
\subsection{The stabilizer of a rational summand}
Let $q=3$, $p\ge5$ and $b\ge2$. As before, $L^+$ denotes the sum of all distinct $B$-translates of $L$. In particular $W=p^b\ge25$, so Lemma~\ref{lem:projection} applies. We first prove that $C_B(L)=C_B(L^+)$. This removes the pointwise kernel on the other summands, so occurrence of every irreducible module, rather than several regular summands, will suffice.
\begin{lemma}\label{lem:kernel}
With $L^+$ as above, $H=C_B(L)$ centralizes $L^+$.
\end{lemma}
\begin{proof}
In the proof of Lemma~\ref{lem:projection} choose one admissible $z$ and the corresponding $r$ and $v'$. Replace $U$ by $rU$ and $z$ by $rz$, so that $U$ is $H$-invariant. The proof shows that $H$ preserves $Qu$ for every $u\in U$ projecting to this fixed $z$. Indeed this holds before translation for every lift of the original $z$, and translation by $r$ does not change a $Q$-orbit.

If the image of $H$ on $L^+$ is nontrivial, choose $h\in H$ whose image has prime order $s$. Choose an $h$-fixed lift $u_0$ of $z$ by averaging. Since projection onto $L$ commutes with $h$ and $H$ fixes $L$ pointwise, $[U,h]$ projects to zero. Hence for every $u\in u_0+[U,h]$ there is an element $g\in Q$ such that $hu=gu$. On any $h$-invariant sum $V$ of summands, the projections of these $u$ form an affine space of dimension at least $\dim[V,h]/2$. Indeed, the projection of $U$ to $V$ is coisotropic and $h$-invariant. Its projection to $[V,h]$ is its commutator space with $h$ by coprimeness, and is coisotropic there.

Suppose $h$ cycles $s$ distinct summands and let $V$ be their sum. If $s\ge5$, the number of projections satisfying $hu=gu$ is at most
$W^6\cdot27^{s-1}$. The first coordinate is arbitrary and each following coordinate has at most $27$ choices. But the affine space has at least $W^{3(s-1)}$ points, a contradiction for $W\ge25$. Here $s\ne3$ by coprimeness.

For a transposition write the two projected coordinates as $a+w$ and $h(a-w)$, with $a$ fixed as a parameter and $w$ varying over a subspace of dimension at least $3b$. The relation on the first coordinate requires
\[
                          a-w=g_1(a+w)
\]
for one of the $27$ operators in the image of $Q$ there. Each gives at most one $w$, since $1+g_1$ is invertible. This contradicts $W^3>27$.

Thus $h$ stabilizes each summand. Choose one, $V$, on which $h$ acts nontrivially and write $Q_V$ for the group induced by $Q$ on it. If $h$ centralizes $Q_V$, then $hu_V\in Q_Vu_V$ forces $hu_V=u_V$ by coprimeness. The affine space above would have zero variation on $[V,h]$, a contradiction. Hence $s=2$ since the automorphism group of $Q_V$ has no prime divisors other than two and three.

Write $u_V=a+w$ with $ha=a$, $hw=-w$. Again $a-w=g_1(a+w)$ has at most one solution per $g_1$. If $h$ inverts the center of $Q_V$ it exchanges the two weight spaces. Thus $\dim[V,h]=3b$ and there are at least $p^{3b/2}>27$ choices of $w$. Otherwise $h$ induces $-I$ on $Q_V/Z(Q_V)$. Every $h$-invariant $Q_V$-orbit has odd size and hence an $h$-fixed point $v_0$. For $u_V=xv_0$ we have $hu_V=h(x)x^{-1}u_V$. Thus it suffices to use the at most $[Q_V:C_{Q_V}(h)]=9$ possibilities $g_1=h(x)x^{-1}$ with $x\in Q_V$. The degree-three intertwiner has largest eigenvalue multiplicity at most two. Thus $\dim[V,h]\ge2b$, giving at least $W>9$ choices. Both cases are impossible.
\end{proof}

\subsection{A regular orbit on one weight space}

The next lemma uses only one regular orbit of the centralizer. In its notation $V$, $Q$ and $m$ correspond to $L$, $Q_0$ and $b$, respectively.
All representations of the extraspecial $p$-group in the proof are ordinary.

\begin{lemma}\label{lem:orbitthree}
Let $p\ge5$ be prime and let $Q$ be extraspecial of order $27$ and exponent three. Let $D$ have order prime to $3p$ and normalize $Q$ in the symplectic group of an $\mathbb F_p$-space $V$. Suppose that $\dim V=6m$, that $C_V(Z(Q))=0$, and that $W=p^m>5$. Write $C=C_D(Q)$ and $Z(Q)=\langle z\rangle$. If $C$ has a regular orbit on $F=C_V(y)$ for some $y\in Q\setminus Z(Q)$, then the sum of the two nontrivial $z$-weight spaces in the extension associated with $V$ contains every irreducible $D$-module.
\end{lemma}

\begin{proof}
Use the extraspecial group of exponent $p$ on $V\times\mathbb F_p$, with multiplication given by half the alternating form in the central coordinate. The reduction to this model is justified in Section~\ref{sec:symp}. A prescribed faithful central character gives the determinant-one extension to $QD$, since $QD$ has order prime to $p$. Denote its restriction to $QD$ by $\mathcal W$. The conclusion on $D$ is unchanged by a linear twist, and any other coprime lift on the extraspecial group is conjugate to this one by an inner automorphism.

Let $D_0=C_D(z)$ and $P=D_0/C$. Then $P$ embeds in a quaternion Sylow $2$-subgroup of $\operatorname{SL}_2(3)$, by the commutator form and the fact that the kernel on $Q/Z(Q)$ in $\operatorname{Aut}(Q)$ is a $3$-group. If $P\ne1$, choose $a\in D_0$ inducing $-I$ on $Q/Z(Q)$. Otherwise set $a=1$.
Choose $x$ with $x^{-1}yx=yz$. When $P\ne1$ we may multiply $x,y$ by central elements so that $a$ inverts both, since $a$ fixes $z$ and squaring is bijective on $Z(Q)$. The resulting $F$ is a $Q$-translate of the initial space, so the orbit hypothesis is preserved.

The three spaces $x^jF$, $j=0,1,2$, give an orthogonal decomposition of $V$. Indeed, on these spaces $y$ acts as $z^j$, and the joint weights of $y,z$ with $z$ nontrivial occur in inverse pairs with the same $j$. Identifying the three spaces by powers of $x$, we see that $C$ acts identically on the three copies of $F$, and $a$, if nontrivial, acts by its restriction on each copy and interchanges the last two. Let $R$ be the group induced on $F$ by $\langle C,a\rangle$. It centralizes $z$ and its order is prime to $3p$.

\medskip\noindent\textit{The three central weights on one factor.}
Let $\Omega$ be the determinant-one representation on the factor for $F$, restricted to $R\times\langle z\rangle$, of degree $W$. It is self-dual. In fact $z+z^{-1}=-1$ on $F$, and there are $u,v\in\mathbb F_p$ with $u^2-uv+v^2=-1$, by surjectivity of the norm in the quadratic field or split quadratic algebra. Thus $u+vz$ reverses the sign of the form and commutes with $R$ and $z$. Its lift inverts the center of the extraspecial group, so uniqueness of the determinant-one extension gives self-duality.

Fix a primitive cube root $\zeta$, and use subscripts $j$ for the eigenvalue $\zeta^j$ of $z$. For $r\in R$ the two elements $rz$ and $rz^2$ have zero fixed space on $F$, since $3\nmid |r|$. Their traces on $\Omega$ are real of absolute value one by the trace formula. They coincide since the Galois automorphism inverting the cube roots and fixing all $|r|$th roots interchanges them and fixes $\pm1$. Hence $\Omega_1\cong\Omega_2$ on $R$, and the virtual character of $\Omega_0-\Omega_1$ has all values in $\{1,-1\}$. By its norm this is a real linear character $\tau$ up to sign. There is therefore a self-dual $R$-module $X$ such that, after tensoring each weight space with $\tau$, the pair $(\Omega_0,\Omega_1)$ becomes
\[
                 (X\oplus 1,X)\quad\text{or}\quad (X,X\oplus 1).
\]
Here $\dim X\ge2$ since $W>5$. Every irreducible $C$-module occurs in $X\oplus X^{\otimes2}$. Indeed $\Omega^{\otimes2}\cong\operatorname{End}(\Omega)$ on $C$, with permutation character on $F$ by the squared trace formula. This contains the regular character by hypothesis, and $X^{\otimes2}$ contains $1$ by self-duality.

\medskip\noindent\textit{A nontrivial central weight on the full space.}
Let $U$ be the determinant-one extension to $Q\rtimes D_0$ of the degree-three module over $z\mapsto\zeta$. The $\zeta$-space of $\mathcal W$ has the form $U\otimes B$ with $B$ a $D_0$-module, by uniqueness of the irreducible $Q$-module over this weight. On $U$ the group $C$ acts trivially, by the determinant condition and $3\nmid |C|$. The $y$-fixed line in $U$ is invariant under $\langle C,a\rangle$. Thus, up to a linear twist, $B$ on this subgroup is the simultaneous space for $z\mapsto\zeta$, $y\mapsto1$ in $\mathcal W$.

The tensor operators agree with the determinant-one extension on $\langle y,z\rangle$ by uniqueness and the determinant condition. In the tensor product of the three factors $\Omega$, the indices of this simultaneous space satisfy $j_0+j_1+j_2=1$ and $j_1+2j_2=0$ modulo three. The resulting triples are $(1,0,0),(2,1,1),(0,2,2)$. Each is stable under $\langle C,a\rangle$. The factor actions just described give the action there up to a linear character, since the tensor operators and the chosen extension implement the same automorphisms of the extraspecial group. In the two cases for $X$, take respectively the first and the last triple. Up to a common linear twist, this gives a subspace of $B$ of the form
\[
                      X\otimes (X\oplus 1)\otimes(X\oplus 1),
\]
with $a$ interchanging the last two positions in addition to its diagonal action if $P\ne1$.

This subspace contains a copy of $X^{\otimes2}$ disjoint from its image under interchange, by taking the trivial summand in exactly one of the last two positions. It also contains such a copy of $X$. Indeed, choose an invariant nondegenerate tensor $b\in X\otimes X$ and take $b\otimes X$. Its intersection with the interchanged copy is zero, since for a nonzero vector in the first copy contraction in the second position has rank $\dim X$, whereas in the other copy it has rank one. Both constructions are invariant under the diagonal action of $R$. Thus every irreducible $C$-module occurs in $B$, and when $P\ne1$ it occurs in a $C$-submodule disjoint from its $a$-translate. A common linear twist merely permutes the $C$-types.

\medskip\noindent\textit{Passage to the full group.}
For any irreducible $D_0$-module $L$, the space $\operatorname{Hom}_C(L,B)$ is a nonzero $P$-module. If $P\ne1$, choose a common $C$-constituent of $L$ and one of the preceding copies and let $f$ be a nonzero $C$-map into that copy. The images of $f$ and $af$ intersect trivially. Since $a^2\in C$, the vector $f-af$ is a nonzero $(-1)$-eigenvector for the central involution of $P$. Every irreducible $P$-module on which the involution acts negatively occurs in $U^*$. Indeed $U$ is faithful on $P$ by its action on $Q$, which acts faithfully on $U$. For $P$ quaternion the assertion follows from its unique faithful irreducible of degree two. For $|P|=4$ the eigenvalues of a generator on $U$ are distinct by the cyclic formula on $Q/Z(Q)$, and determinant one forces them to be $1,i,-i$. The cases $|P|\le2$ are immediate. Consequently
\[
             \operatorname{Hom}_{D_0}(L,U\otimes B)
             \cong \big(U\otimes\operatorname{Hom}_C(L,B)\big)^P\ne0.
\]
Finally $D_0$ stabilizes the chosen nontrivial central weight, and its distinct translates give the induced module on their sum. Thus Frobenius reciprocity gives all irreducible $D$-modules. \qedhere
\end{proof}

\step{Application to the tower}
For $p\ge5$ and $b\ge2$, apply Lemma~\ref{lem:orbitthree} with $V=L$, $m=b$ and $Q=Q_0$, using Lemma~\ref{lem:projection}. The sum $T_1$ of the nontrivial $z$-weight spaces contains every irreducible $D$-module. The $z$-fixed space $T_0$ is nonzero, since the traces at $z,z^2$ have absolute value one and the degree is $W^3$.

By Lemma~\ref{lem:kernel}, $H=C_B(L^+)=C_B(L)$, so $D$ is the stabilizer of $L$ in $B/H$. In the tensor product on $L^+$ choose $T_1$ at $L$ and the translated $T_0$ at every other summand. The sum of the translates of this tensor space is direct and affords induction from $D$, up to a linear twist as in Lemma~\ref{lem:colors}. On $D$ the chosen space contains every irreducible, since tensoring a module containing all irreducibles with any nonzero module preserves this property by tensor duality. Frobenius reciprocity now gives every irreducible of $B/H$. Since $M^H\ne0$, the extension argument of Section~\ref{sec:symp} gives $M^B\ne0$, a contradiction.

\subsection{Characteristic two}
Assume $p=2$.
Here $D=C$, since $D/C$ embeds in $\mathrm{GL}_2(3)$ and $(|D|,6)=1$. For $W\ge32$ Lemma~\ref{lem:projection} and the graph argument of Section~\ref{sec:largeprime} give at least $3W$ regular modules on the chosen summand. Use its $B$-orbit as at the end of Section~\ref{sec:largeprime}.

For $W=2,4,8,16$ the action on $F$ embeds $C$ in the unitary isometry group $\mathrm{GU}_b(2)$, by the adjoint involution on $\mathbb F_4$. The part of the unitary group order prime to six is one for $b\le3$ and five for $b=4$, by the factors $2^i-(-1)^i$. In the latter case a nonidentity element moves at least two dimensions over $\mathbb F_4$ on $F$, since $5\nmid 4-1$. Its fixed dimension on $L$ is at most twelve over $\mathbb F_2$. Thus $16^3-4\cdot2^6>2\cdot5$. The trace bound gives two regular modules in every case.

\subsection{Multiplicity one in odd characteristic}
Suppose $p\ge5$, $b=1$. Over a splitting field write $L=Y\oplus Y^*$ with $\dim Y=3$. Here $C$ acts by inverse scalars of order dividing $p-1$ or $p+1$, and $|C|\le(p+1)/3$ by coprimeness. Let $D_0=C_D(Z(Q_0))$. If $D_0=C$, then $|D|\le2(p+1)/3$. Elements outside $D_0$ interchange $Y$ and $Y^*$, so their fixed dimension is even and at most three. Thus $p^3-(|D|-1)p\ge3|D|$ suffices.

Otherwise $D_0/C$ is a nontrivial subgroup of $Q_8$. A lift of $-I$ from $D_0/C$ has two eigenspaces on $Y$ of dimensions one and two, since its square is scalar and it is nonscalar. Its conjugates differ by scalars on $Y$. The two lines on $Y,Y^*$ therefore give a $D$-invariant rational symplectic plane $V_1$, since the decompositions are dual and Frobenius preserves dimensions. Write $V_2=V_1^\perp$, $K=C_D(V_1)$, $H=D/K$ and $h=|H|$.

We have $K\le D_0$, since elements outside $D_0$ interchange the lines, and $K\cap C=1$ by the scalar action. Thus $K$ embeds in $Q_8$ and acts freely on $V_2\setminus\{0\}$. Indeed its unique involution, if present, fixes exactly $V_1$, and every nontrivial cyclic subgroup contains that involution. For the extension $\omega_2$ on $V_2$ the virtual character
$\omega_2|_K-((p^2-1)/|K|)\reg_K$ has degree one and norm one by the trace formula. Thus $\omega_2|_K$ contains at least $(p^2-1)/|K|\ge3$ regular modules.

Let $\omega_1$ denote the corresponding character for $V_1$. On $V_1$ the image $H_0$ of $D_0$ is cyclic of order at most $(p+1)/3$ by the same scalar argument, and $[H:H_0]\le2$. Each nonidentity element of $H$ acts freely off zero on the plane. Since $h<p+1$, every linear character occurs in $\omega_1$ by the trace bound. Every nonlinear character $\rho$ has degree two and vanishes outside $H_0$, by induction from the cyclic subgroup of index two. Hence
\[
     \langle\omega_1,\rho\rangle_H\ge
           2(p-|H_0|+1)/h\ge2 .
\]
Consequently $\omega_1$ contains $\reg_H$. The product of its inflation with $\omega_2$ contains $\operatorname{Ind}_K^D(\omega_2|_K)$ and hence three regular $D$-modules. This completes degree three.

\section{Constituents of higher degree}\label{sec:higher}
We now assume $d=q^a$ with $a\ge2$. We first decompose $L$ into $d$ isomorphic $C$-modules. Let $z$ generate $Z(Q_0)$. A maximal totally isotropic subspace of $Q_0/Z(Q_0)$ lifts to an abelian subgroup $\langle z\rangle\times I$. Let $Y=C_L(I)$. The $d$ distinct translates of $Y$ give an orthogonal decomposition of $L$ into copies of $Y$, each of dimension $2eb$. Indeed, for each faithful central weight the $d$ extensions to this abelian subgroup are transitively permuted by $Q_0$, and inverse weights pair in the same translate. The action of $C$ is identical on all copies and faithful on each.

Two copies of $Y$ admit the invariant Lagrangian of Section~\ref{sec:largeprime}. Thus $r$ regular $C$-orbits on $Y$ give at least $rW^{d-2}$ regular modules on restriction to $C$. Even without such an orbit, two disjoint pairs of copies give a Lagrangian isomorphic to $Y\oplus Y$ on their sum. By \cite[Theorem~1.1]{HP} its dual has a regular $C$-orbit. This gives at least $W^{d-4}$ regular modules on restriction to $C$.

\subsection{Estimates in degree nine}
Here $q=3$ and $a=2$, so $e=1$ and $W=p^b$. Write $D_0=C_D(z)$, $j=[D:C]$ and
$P=|\Sp_4(3)|_{(3p)'}$. Then $[D:D_0]\le2$, $D_0/C\le\Sp_4(3)$, and $P\le640$, with $P=128$ for $p=5$. The kernel on the central quotient in the group of automorphisms fixing $z$ is a $3$-group, which justifies the embedding.

An intertwiner for an element of order $s>1$ in $D_0/C$ has largest eigenvalue multiplicity at most $\lfloor(9+3(s-1))/s\rfloor$ on the degree-nine factor. Indeed every nonidentity power moves at least two dimensions on the symplectic four-space by coprimeness, so its absolute trace after normalization is at most three by the endomorphism basis. Apply Fourier inversion as in Section~\ref{sec:largeprime}. The bound is six for an involution and at most four otherwise, since $3\nmid s$. There are $91$ involutions in $\Sp_4(3)$, namely $-I$ and the involutions with a nondegenerate plane as negative space. The number of such planes is $80\cdot27/(8\cdot3)=90$ by counting symplectic pairs. Outside $D_0$ the two central weights are interchanged. Thus, with $m(\rho)$ as in Section~\ref{sec:largeprime},
\[
 jm(\rho)\ \ge\ rW^7-91W^6-640W^4-640W^{9/2}.
\]
If $C$ has a regular orbit on $Y$, then $r\ge3$ by adjoining $z$. For $W\ge49$ the right side exceeds $3j$, since after division by $W^6$ it exceeds $50$ and $j\le1280$.

\step{Characteristic two}
Here $D=D_0$, $j\le5$. An element of order five in $\Sp_4(3)$ acts irreducibly since three has order four modulo five. The multiplicity bound improves to $\lfloor(9+4)/5\rfloor=2$. Using four copies of $Y$ as above gives
$jm(\rho)\ge W^5-4W^2\ge16>2j$.

\step{Multiplicity one in odd characteristic}
Here $r\ge3(W-1)$ by the scalar argument in Section~\ref{sec:largeprime}. This suffices already at $W\ge11$ in the displayed bound. For $p=5,7$ we have $|C|\le2$. Two lifts of an involution, if present, differ by $-I$. Their fixed dimensions on a degree-nine factor sum to at most nine and neither exceeds six. Their total contribution divided by $p^9$ is at most $p^{-3}+p^{-6}$ by convexity. Outside $D_0$ the fixed dimension on $L$ is even and at most nine. With $\Sigma=\sum_{1\ne g\in D}|\omega(g)|$, we obtain
\[
 \frac{\Sigma+3|D|}{p^9}
 \le p^{-9}+91(p^{-3}+p^{-6})+4P p^{-5}+12P p^{-9}<0.90 .
\]

\step{Small multiplicities in characteristic five}
For $b=2,3,4$ the action on $Y$ embeds $C$ in $\mathrm{GU}_b(5)$. Its order prime to $15$ is at most $c=16,224,46592$, respectively, by the factors $5^i-(-1)^i$. A nonidentity element of $C$ moves at least one dimension over $\mathbb F_{25}$ on each copy. Outside $C$ the fixed proportion on $L$ is at most $2/3$. Thus
\[
       (\Sigma+3|D|)/W^9
          \le c\,5^{-9}+256c(W^{-3}+3W^{-9})<1.
\]

\step{The two central weights defined over the ground field}
If $p\equiv1\pmod3$ and $b\ge2$, then $W\ge49$. We have $Y=Y_1\oplus Y_1^*$ with $C$ faithful on $Y_1$. By \cite[Theorem~1.1]{HP} two vectors of $Y_1$ have trivial common stabilizer, and by Lemma~\ref{lem:abelian} the second can be replaced by a dual vector with the same stabilizer. Thus $C$ has a regular orbit on $Y$. This completes the cases in which a uniform estimate suffices.

\subsection{The two conjugate central weights}
Assume $p\equiv-1\pmod3$ with $p\ge11$, $b\ge2$, or $p=5$, $b\ge5$. We use the choice of translate in the tower to obtain a regular orbit of $C$ on $Y$.

Choose a noncentral $x\in Q_0$ and let $R=C_L(x)$. Then $\dim R=6b$ and $C_{Q_0}(x)/\langle x\rangle$ is extraspecial of order $27$ on $R$. Choose generators of this quotient modulo its center acting as $y$ and $s$, with $s^{-1}ys=yz$. Regard $R$ as a space over $k=\mathbb F_{p^2}$ with $z$ acting by a primitive cube root $\zeta$. Write $\bar t=t^p$ on $k$, $\delta=\zeta-\zeta^{-1}$ and $\beta$ for the alternating form on $R$. Trace duality defines a form $\mathcal H$ by
\[
       \beta(tu,v)=\operatorname{Tr}_{k/\mathbb F_p}\bigl(\delta t \mathcal H(u,v)\bigr)
       \qquad(t\in k).
\]
Since $\beta(tu,v)=\beta(u,\bar t v)$ and $\bar\delta=-\delta$, the form $\mathcal H$ is Hermitian, linear in the first variable and nonsingular. By the norm of $u$ we mean $\mathcal H(u,u)$. Every symplectic operator commuting with $z$ preserves this Hermitian form.

The three eigenspaces of $y$ give $R=Y^3$ with $Y=C_R(y)$, identified by powers of $s$. In these coordinates $y$ acts by $\operatorname{diag}(1,\zeta,\zeta^2)$ and $s$ by cyclic shift. We use also the eigenspace decomposition for $s$, with the roles of the two generators interchanged. Both decompositions are orthogonal with isometric summands. Write $X_R$ for the projection of $U$ on $R$.

\begin{lemma}\label{lem:norms}
In one of these two decompositions $X_R$ contains a vector whose three Hermitian norms are pairwise distinct, or in the first decomposition it contains
\[
                         (u,2\zeta^j u,-2\zeta^{-j}u)
                         \qquad (u\ne0)
\]
after a cyclic relabeling.
\end{lemma}
\begin{proof}
Suppose neither decomposition gives three distinct norms. In either decomposition the three differences of norms are quadratic forms on the $\mathbb F_p$-space $X_R$, and their product vanishes at every point. For a difference between two coordinates, let $g$ be the corresponding diagonal generator multiplied by the central scalar making its eigenvalue on the third coordinate one. Then $T=g-g^{-1}$ multiplies the chosen pair by opposite nonzero imaginary scalars. The derivative of the difference at $a$ in direction $v$ is a nonzero constant times the alternating pairing of $Ta$ with $v$, by polarization.

If one difference in the first decomposition is identically zero, then $T X_R\le X_R^\perp\le X_R$. Since $1+T^2/3$ projects onto the remaining coordinate, $X_R$ contains a nonzero vector supported there. Indeed its projection there is coisotropic. For $p>6$ such a difference always exists: the product of the three differences has degree six and vanishes on $X_R$, so it is the zero polynomial; hence one of its three quadratic factors is zero.

For use in either decomposition, suppose $a\in X_R$ has all three norms equal. On the line $a+t v$ the product of differences has degree at most six, a root of order at least three at zero and at least four other roots. Thus it is the zero polynomial. Its cubic coefficient shows that at least one of the three derivatives at $a$ is identically zero on $X_R$, since the product of the three linear forms vanishes and $p>3$. If no difference is identically zero, all three derivatives vanish. Indeed, if exactly one vanished, the quartic coefficient would be the product of its nonzero quadratic form and the other two nonzero derivatives. If exactly two vanished, the coefficient of degree five would be the product of their two nonzero quadratic forms and the remaining nonzero derivative. Neither product can vanish. Thus all three derivatives vanish.

It remains to obtain a vector supported on one coordinate for $p=5$ if no difference is identically zero in the first decomposition. The kernel in $X_R$ of the first coordinate has dimension at least $3b-2b=b\ge5$. The other two norms have a common zero there other than the origin by Chevalley--Warning. For this vector the three derivatives vanish. Comparing any nonzero coordinate with the zero first coordinate gives a nonzero $Ta$ supported on that coordinate in $X_R^\perp\le X_R$.

We may now take $a=(u,0,0)\in X_R$ with $u\ne0$. Its three projections to the eigenspaces of $s$ have equal norm, since each is the sum of $a,sa,s^2a$ with coefficients of norm $1/9$. The derivative argument gives $(\zeta^j s-\zeta^{-j}s^{-1})a\in X_R^\perp$ for some $j$. Adding twice this vector to $a$ proves the assertion.
\end{proof}

\step{The stabilizer of the projection}
Choose $a$ and a decomposition as in Lemma~\ref{lem:norms}. Let $m$ be a nonzero projection of $a$ onto one of the three summands, say $Y$. This $Y$ is the fixed space of a complement to the center in the preimage of a maximal totally isotropic subspace of $Q_0/Z(Q_0)$. We may therefore use its nine translates in the decomposition of $L$ at the start of this section.

Translate the entire configuration, including the generators and coordinate spaces, as in Section~\ref{sec:prime}, so that no member of $\mathcal S$ is properly contained in $A_m$. Let $\chi$ be the character defined there by commutation with $x$.

Let $X$ be the projection of $U$ on $L$. The fibre in $X$ over $a$ has at least $p^{9b-6b}=W^3$ elements. There are $81$ subgroups of order three outside $\ker\chi$ in $Q_0$, and the fixed space of each projects injectively to $R$ by the cyclic permutation of the three $x$-eigenspaces on each absolute type. Since $(1-1/p)W^3>81$, the points $f$ of the fibre with $(Q_0)_f\le\ker\chi$ affinely span it.

Suppose $h\in B_\theta\cap A_\chi$ and $hf=rf$ for such a point and some $r\in Q_0$. Iterating gives $\chi(r)^{|h|}=1$, so $r\in C_{Q_0}(x)$. Also $h$ fixes $x$ modulo the center, by the commutator form, and hence fixes $x$ by coprimeness. Thus $ha=ra$. The image of $B_\theta\cap A_\chi$ on $Q_0$ embeds in
$\Sp(\bar x^\perp/\langle\bar x\rangle)\cong\mathrm{SL}_2(3)$, where $\bar x=xZ(Q_0)$. Indeed the kernel acts trivially on the factors of the flag
$0<\langle\bar x\rangle<\bar x^\perp<Q_0/Z(Q_0)$ and on the center, so induces a $3$-group.

If the image of $h$ is nontrivial, some power induces $-I$ on this two-space, since $3\nmid |h|$. The power still sends $a$ to a translate under $C_{Q_0}(x)$. Composing with the inverse translation gives an operator fixing $a$ and inducing $-I$ on the central quotient of the group of order $27$. It conjugates the diagonal generator to its inverse times a central scalar, so interchanges two eigenspaces and fixes the third. This contradicts distinct norms. In the second case of the lemma the maps of this operator between the coordinates are the same $k$-linear map up to cube roots of unity, since it also conjugates the shift to its inverse times a central scalar. The fixed coordinate forces that map to send $u$ to a cube-root multiple of $u$. But $1,2,-2$ have distinct images in $k^\times/\langle\zeta\rangle$, since $\mathbb F_p^\times\cap\langle\zeta\rangle=1$. Thus no interchange is possible.

Consequently $h$ centralizes $Q_0$ and fixes $f$ by coprimeness. It fixes $a$ and all its coordinates. For each of these $f$ choose a lift $u\in U$. The two applications of Lemma~\ref{lem:linear} in Lemma~\ref{lem:projection} require only $Q_u\le\ker\chi$ and $Q_u\cap R_\theta\le\ker\eta$, where $R_\theta$ is the preimage of $Z(Q_0)$ and $\eta$ is its scalar character. Both hold since $f\ne0$ and $(Q_0)_f\le\ker\chi$. With $J=B_{Qu}$ we therefore obtain
\[
             A_{v'}\le B_{ru}\le J\cap A_\theta\cap A_\chi\le A_m
\]
for some $r\in Q$ and translate $v'$ as in Lemma~\ref{lem:joint}. The last inclusion follows from the preceding argument applied to $f$. All inclusions are equalities since $A_{v'}\in\mathcal S$. Thus $H=A_m$ centralizes $Q_0$ and fixes all admissible $f$, hence fixes $X\cap R^\perp$ pointwise. As in Lemma~\ref{lem:projection}, $H$ preserves $rX$ and commutes with $r$ on $L$, so it preserves $X$. Also $M^H\ne0$ by the $\mu$-component of $v'$.

With $c=\dim[Y,H]$, we have
\[
               9c/2\le\dim[X,H]\le\dim[R,H]=3c
\]
by coisotropy and injectivity of projection on $[X,H]$. Hence $H=C_B(L)$ and $C_m=1$. This gives the required regular orbit on $Y$. The estimate for $W\ge49$ now applies. Using the $B$-orbit of $L$ as in Section~\ref{sec:largeprime} finishes degree nine.

\subsection{Degrees at least twenty-five}
Assume $d=q^a\ge25$, $a\ge2$, with $q$ odd. Write
\[
 v_0=\frac{(q-1)d}{2q},\qquad j=[D:C],\qquad
 J=2e\prod_{i=1}^a(q^{2i}-1)_{p'}<q^{a(a+1)+1}.
\]
Then $j\le J$ by the action on central weights and the embedding $C_D(z)/C\le\Sp_{2a}(q)$. Every element outside $C$ has fixed proportion at most $(q+1)/(2q)$. Indeed an element moving a central weight permutes the weights without fixed points. Otherwise, for projective order $s>1$ on an absolute degree-$d$ factor, every nonidentity projective power has trace of absolute value at most $d/q$ after normalization. This follows from the endomorphism basis on $Q_0/Z(Q_0)$, since the corresponding symplectic operator moves at least two dimensions. The largest eigenvalue proportion is at most $(1+(s-1)/q)/s$, as required.

Using the two pairs of copies of $Y$ in Section~\ref{sec:higher} and separating $C$ in the inner product gives
\[
         jm(\rho)\ge W^{d-v_0}\big(W^{v_0-4}-(j-1)\big).
\]
Thus $W^{v_0-4}\ge j$ suffices, since then
$W^{d-v_0}/j\ge W^{d/q+4}\ge\min(p,q)$. We prove the inequality separately for $q\ge5$ and $q=3$, treating two small cases directly.

\step{Primes at least five}
If $q\ge7$, or $q=5$ and $a\ge3$, then
$v_0-4\ge2(a(a+1)+1)$. This holds at $(q,a)=(7,2),(5,3)$ and follows by induction since $v_0$ is multiplied by $q$ at each successive step. Now $W^2\ge q$ suffices. For $q=5$, $a=2$ we have $v_0-4=6$. If $p$ is odd then $W\ge9$, so $W^6>5^7$. If $p=2$ then $j\le4\cdot3\cdot39=468<4^6$.

\step{The prime three}
Here $v_0=3^{a-1}$. For $a\ge5$ we again have $v_0-4\ge2(a(a+1)+1)$. For $a=4$ and $p$ odd, $5^{23}>3^{21}$ suffices. If $p=2$, the action on the center is trivial and the odd part of the product gives $j\le455\cdot205<2^{23}$.

Let $a=3$. For odd $p$ and $b\ge2$ we have $W^5\ge5^{10}>3^{13}$. For $p=2$ and $b\ge2$ we have $W^5\ge4^5>455\ge j$.

Finally let $a=3$, $b=1$. If $p$ is odd, then $Y$ has at least $3(W-1)$ regular $C$-orbits by the scalar argument. Using a single pair of copies of $Y$ replaces $W^{v_0-4}$ in the bound by
\[
     3(W-1)W^{v_0-2}\ge12\cdot5^7=937500
                         >2\cdot8\cdot80\cdot728=931840\ge j .
\]
If $p=2$ then $C=1$, since the unitary group in dimension one has order three. We can use the full degree $W^d$ on $C$, and $2^{v_0}=512>455\ge j$. In both cases $W^{18}>\min(p,3)j$. This completes the uniform estimates. By the argument at the end of Section~\ref{sec:tensor}, they contradict Lemma~\ref{lem:project}. Together with the cases where we chose a particular translate, this proves Proposition~\ref{prop:odd}. \qed

\section{The case of a preceding 2-group}\label{sec:two}
We return to the notation of Section~\ref{sec:tensor}, now with $q=2$. Thus $p$ is odd. We first state the local result used in this case. Its proof in Section~\ref{sec:estimates} is independent of the tower.

Let $T$ be an extraspecial group of order $p^{1+n}$, and let $V=T/Z(T)$ with its commutator form. Suppose a group $D$ of order prime to $pq$ acts on $T$ fixing its center and acts faithfully on $V$. Fix a faithful linear character of $Z(T)$ and write $\omega$ for the character on $D$ of the determinant-one extension in Section~\ref{sec:extensions}.

\begin{theorem}\label{thm:local}
Suppose $D$ normalizes a $q$-subgroup $Q$ of $\operatorname{Sp}(V)$ of class at most two and of exponent dividing four. Assume that every absolutely irreducible constituent of $V|_Q$ is nonlinear and that $V$ admits no proper orthogonal decomposition into nonzero $Q$-invariant subspaces permuted by $D$.

Then $\omega$ contains $k=2$ copies of $\operatorname{reg}_D$, with the following possible exceptions.
\[
\begin{array}{cccll}
p&q&n&Q&D\\ \hline
5&2&2&Q_8&C_3\\
3&2&4&2^{1+4}_{-}&C_5\\
5&2&4&Q_8&C_3\times C_3
\end{array}
\]
Here $2^{1+4}_{-}$ denotes the extraspecial group of order $32$ of minus type. In each exception the trivial character occurs once and every other irreducible character occurs at least twice.
\end{theorem}

The three exceptional characters occur in the work of Berger, Hargraves and Shelton \cite[Theorem~(5.2), parts (3), (5) and (4), pp.~85, 87]{BHS}. In the order of the table, they are
\[
 2\rho_3-1_{C_3},\qquad 2\rho_5-1_{C_5},\qquad
 (2\rho_3-1_{C_3})\boxtimes(2\rho_3-1_{C_3}),
\]
where $\rho_s$ is the regular character of $C_s$ and $\boxtimes$ denotes the external tensor product. The groups $A,P,R$ of \cite{BHS} correspond to $D,Q,T$, respectively. Hypothesis~(5.1) there requires $D$ to be nilpotent, $Q$ to be extraspecial and $V$ to be form quasiprimitive for $QD$. Theorem~(5.2) of \cite{BHS} seeks three regular summands. Its additional alternative (1) concerns the absence of a regular orbit of the induced operator group on the central quotient $\overline P=P/Z(P)$, which corresponds here to the action of $D/C_D(Q)$ on $Q/Z(Q)$. Theorem~\ref{thm:local} guarantees at least $2$ regular summands outside the three cases above, without a regular orbit assumption or a nilpotence assumption on $D$.

\subsection{Reduction to the three exceptions}\label{sec:blocks}
Suppose $(i,v)$ is exceptional and all absolute constituents of $Q$ on $E_\mu$ are nonlinear.

Take for $L$ the sum of one $\Gamma$-orbit of rational summands. Let $U$ again denote the orthogonal projection of $\Delta^\perp$ onto $L$, as in Section~\ref{sec:tensor}. Choose $0\ne m\in U$ and apply Lemma~\ref{lem:project} with $z=m$. We obtain a group $D$ and an extension containing no regular $D$-module. By Lemma~\ref{lem:colors} there is a rational summand $V_0$ for which the extension on the group $J$ induced by its stabilizer in $D$ contains fewer than $k=\min(p,q)$ regular summands. Write $Q_0$ for the image of $Q$ on $V_0$.

Choose an orthogonal decomposition of $V_0$ into nonzero nondegenerate $Q_0$-invariant summands permuted by $J$, with as many summands as possible. Let $H$ be the setwise stabilizer of one of these summands and let $\overline H$ be the group induced on it. The group $Q_0$ acts faithfully on the summand because Frobenius and duality preserve kernels. Its class and exponent satisfy the required bounds by Section~\ref{sec:tower}, and all its absolute constituents on the summand are nonlinear. The group $\overline H$ acts faithfully, has order prime to $pq$, and normalizes the image of $Q_0$. Any proper orthogonal decomposition of the summand into $Q_0$-invariant subspaces permuted by $\overline H$ would induce a refinement on all its $J$-translates, contrary to maximality. Thus the induced groups on the summands satisfy the hypotheses of Theorem~\ref{thm:local}.

If the extension on every summand contained $k$ regular summands, Lemma~\ref{lem:colors} would imply the same for $V_0$. Thus at least one summand gives an exceptional case of Theorem~\ref{thm:local}. In particular $q=2$ and $J$ has odd order. On each exceptional summand the extension contains at least one regular summand. For a decomposition into $J$-invariant sums of these subspaces, if their extensions contain $r_j$ regular summands for the respective images of $J$, their tensor product contains at least $\prod_j r_j$ regular summands for $J$, by restriction from the product of those images.

\step{The action on an exceptional summand}
Write $s=3$ if $Q_0=Q_8$ and $s=5$ if $Q_0=2^{1+4}_{-}$. The conjugation action of $J$ on $Q_0$ has order dividing $s$. Indeed the kernel of the action of $\operatorname{Aut}(Q_0)$ on $Q_0/Z(Q_0)$ is a $2$-group. In the first case $|\operatorname{GL}_2(2)|=6$. In the second case the action preserves the quadratic form given by squaring, $|\operatorname{O}_4^-(2)|$ has odd part $15$, and $3\nmid |J|$.

An element of $J$ fixing one summand pointwise centralizes $Q_0$ since its commutators with $Q_0$ act trivially on that summand, where $Q_0$ is faithful. On a single absolutely irreducible copy the symplectic centralizer consists of scalars of order at most two. On two copies of the quaternion plane over $\mathbb F_5$ it is an orthogonal group of dimension two, of order eight or twelve. Indeed the form is the tensor product of the alternating form on the plane and a nonsingular symmetric form on the multiplicity space, by Schur's lemma. The two orders follow from the split and nonsplit tori.

It follows from the orders in Theorem~\ref{thm:local} that the stabilizer of each exceptional summand induces $C_s$ on $Q_0$. Write $\psi:J\to C_s$ for this action. The group induced on the $j$th summand is $C_s\times K_j$, with first projection $\psi$ and $K_j=1$ or $C_3$. Choose the splitting on one summand of each orbit.

\step{Several exceptional summands}
Suppose there are $b\ge2$ exceptional summands. Fix a representative in each $J$-orbit. If $g\in J$ carries a representative to another summand, choose an element $h$ of the representative's stabilizer with $\psi(h)=\psi(g)^{-1}$. Then $gh\in\ker\psi$ carries the same representative to that summand. Writing $P_0$ for the permutation image on these summands, the group induced on their sum embeds in
\[
                C_s\times\left(\left(\prod_{j=1}^b K_j\right)\rtimes P_0\right),
\]
with diagonal $C_s$, since every local operator for $g\in J$ has first projection $\psi(g)$. The tensor action obtained from the determinant-one extensions on orbit representatives by Lemma~\ref{lem:distinguished} is the restriction of this product action, up to a linear twist.

Fix $\alpha\in\operatorname{Irr}(C_s)$. Since $s\ge3$, we can choose $b$ nontrivial characters $\alpha_j$ of $C_s$ with product $\alpha$ (at most two choices for the penultimate character are forbidden). On the $j$th summand the $\alpha_j$-space contains two regular summands for $K_j$, since all characters over $\alpha_j$ are nontrivial. Use the determinant-one extensions and index the two regular summands by the same two colors for each nontrivial weight on all summands in an orbit. As $P_0$ has odd order, a distinguishing two-coloring and its complement are inequivalent by the argument in the proof of Lemma~\ref{lem:colors}. The orbits of the two corresponding basis tensors under $(\prod K_j)\rtimes P_0$ are regular and disjoint. Both lie over $\alpha$, since permutation preserves the product of the weights. Varying $\alpha$ gives two regular summands for the displayed group, and hence for the image on the exceptional summands.

If there is just one exceptional summand, its extension contains one regular summand. By Lemma~\ref{lem:colors}, the extension for each orbit of nonexceptional summands contains two regular summands. Taking the corresponding tensor products gives at least two regular summands on $J$ unless $V_0$ consists of a single exceptional summand. This proves that $V_0$ itself is one of the three exceptions.

\step{The actions on the rational summands}
By transitivity of $\Gamma$ all rational summands in $L$ have the same dimension and isomorphic actions of the preceding section, after conjugating its image by an element of $\Gamma$. For each $0\ne m\in L$ choose $y$ as in Lemma~\ref{lem:project} and write $D(m)=A_{y\mu}/C_{A_{y\mu}}(yL)$. The quotient may change with $m$. The rational summands and their $Q$-actions are unchanged, and each $D(m)$ has order prime to $2p$ and normalizes the image of $Q$ on $L$.

For a rational summand $L_j$, let $S$ be its setwise stabilizer in $D(m)$ and let $N=C_{D(m)}(L_j)$. We need a bound on the group $\overline S=S/N$ induced on $L_j$. It normalizes the image $Q_j$ of $Q$ in $\Sp(L_j)$ and has order prime to $2p$.

If $p=5$ and $Q_j=Q_8$ acts irreducibly on a plane, its symplectic centralizer is $\{\pm1\}$. Thus $\overline S$ embeds in $\operatorname{Aut}(Q_8)\cong S_4$, so $|\overline S|$ divides three.

If $p=3$ and $Q_j=2^{1+4}_{-}$, its symplectic centralizer is again $\{\pm1\}$. The action of $\overline S$ on $Q_j$ is faithful. Automorphisms acting trivially on $Q_j/Z(Q_j)$ form a $2$-group, so the odd-order group $\overline S$ acts faithfully on this quotient as well. It preserves the quadratic form given by squaring and hence embeds in $\operatorname{O}_4^-(2)\cong S_5$. Since $3\nmid|\overline S|$, its order divides five.

Finally suppose $p=5$ and $Q_j=Q_8$ acts on two copies of its irreducible plane. The symplectic centralizer is $\operatorname{O}_2^\epsilon(5)$, of order eight or twelve. Both the kernel and the image of $\overline S\to\operatorname{Aut}(Q_j)$ have order dividing three. Hence $|\overline S|$ divides nine. On two orthogonal symplectic planes we can take independent cyclic groups of order three. Their product is a Sylow $3$-subgroup of $\Sp_4(5)$, since $|\Sp_4(5)|_3=9$.

\section{Stabilizers in the exceptional cases}\label{sec:small}

Let $L$ and its rational summands be as in Section~\ref{sec:blocks}. We call each such summand a block. Fix a block $L_j$ and choose $0\ne m\in L_j$, without requiring $m\in U$. With $y$ chosen so that $\ell_A(A_{ym})=t_i(m)$, write $D=D(m)$ for the remainder of this section. As above, $S$ stabilizes $L_j$ setwise and $N=C_D(L_j)$. Write $2a$ for the dimension of each block. We have reduced the possibilities to
\[
\begin{array}{ccl}
p&a&\text{group containing the image of }S\\ \hline
5&1&C_3\\
3&2&C_5\\
5&2&C_3\times C_3\text{ on two orthogonal planes}.
\end{array}
\]

It remains to prove that the pointwise kernel $N$ is trivial. The coisotropic
space $U$ supplies enough vectors whose stabilizers lie in $N$; the projection
lemma will then force $N$ to fix $U$.

\begin{lemma}\label{lem:span}
The vectors $0\ne z\in U$ for which $D_z\le N$ span $U$.
\end{lemma}
\begin{proof}
We use the linear Hall theorem: subspaces $X_1,\ldots,X_r$ of a vector space have linearly independent representatives $x_i\in X_i$ if and only if
\[
                  \dim\sum_{i\in I}X_i\ge |I|
                  \qquad(I\subseteq\{1,\ldots,r\}).
\]
The usual induction proves this statement: split the family when equality holds for a proper nonempty subfamily, and otherwise choose a nonzero representative and pass to the quotient by its span.

Consider the $D$-orbit of $L_j$. In the third case its two planes induce, by conjugacy, an ordered pair of planes on every block; this is independent of the conjugating element because $S$ preserves both planes. For each block take $a$ copies of the space in $U^*$ obtained by restricting functionals supported on that block. In the third case take instead the two spaces obtained from its two planes. The projection of $U$ on every sum of the indicated blocks or planes is coisotropic, so its dimension is at least half the dimension of that sum and hence at least the size of the corresponding subfamily. The linear Hall theorem therefore gives independent functionals $\lambda_{k,1},\ldots,\lambda_{k,a}$, supported on the respective blocks and, in the third case, one on each plane.

Let $R_j\le U^*$ consist of all restrictions of functionals supported on $L_j$. Extend the selected $a$ elements of $R_j$ to a basis of $R_j$. Basis exchange allows each added element to replace at most one previously selected functional from another block. Since $a\le\dim R_j\le2a$, at most $a$ functionals are lost. Omit a block in the first two cases if its selected functional is lost, and in the third case only if both are lost. Hence at most one block is omitted for $p=5$ and at most two for $p=3$. On every other block distinct from $L_j$, retain one functional for $p=5$ and two for $p=3$; in the third case the retained functional is supported on one plane. Together with the chosen basis of $R_j$, these restrictions remain independent.

Let $U_j$ be the image of $U$ in $L_j$ and let $\pi_j:U\to U_j$ be the projection. Choose $0\ne z_j\in U_j$, requiring both plane components to be nonzero in the third case. Such vectors span $U_j$: there the excluded vectors lie in two proper subspaces of $U_j$, whose union has at most $2|U_j|/5$, whereas a proper subspace containing all the remaining vectors would have at most $|U_j|/5$ elements.

For every retained block $L_k\ne L_j$, exclude the values of its retained functionals on $d z_j$ as $d$ ranges over the elements carrying $L_j$ to $L_k$. There are at most three excluded values in $\mathbb F_5$ and at most five in $\mathbb F_3^2$. In the third case the first bound holds because the functional is supported on one plane. The remaining values affinely span the relevant coordinate space: at least two values remain in $\mathbb F_5$, while more than the three points of a line remain in $\mathbb F_3^2$. Independence of the restrictions now shows that vectors with these permitted values affinely span the fibre $\pi_j^{-1}(z_j)$.

If $z$ is one of these vectors, then the $D_z$-orbit of $L_j$ is contained in $L_j$ together with the omitted blocks. Its length is at most two for $p=5$ and at most three for $p=3$. Since $(|D|,2p)=1$, $D_z$ stabilizes $L_j$. It fixes $z_j$, and the induced action on $L_j$ is trivial: an element of order three on a symplectic plane over $\mathbb F_5$, or of order five on the four-dimensional space over $\mathbb F_3$, fixes no nonzero vector, since $\operatorname{ord}_3(5)=2$ and $\operatorname{ord}_5(3)=4$; in the third case both plane components of $z_j$ are nonzero. Thus $D_z\le N$. The permitted $z_j$ span $U_j$, and for each of them the constructed vectors affinely span its fibre. Their union therefore spans $U$.
\end{proof}

\begin{proof}[Proof of Proposition~\ref{prop:descent}]
Suppose \eqref{eq:one} fails. Choose a central character $\mu$ occurring in $v$ as in Section~\ref{sec:tower}. If a linear constituent occurs on $E_\mu$, its inflation to $P_{i-1}$ is nontrivial since $C_{E_\mu}(Q)=0$. Proposition~\ref{prop:twosteps} gives \eqref{eq:two}.

We may therefore suppose that all constituents are nonlinear. Proposition~\ref{prop:odd} excludes odd $q$. For $q=2$, Section~\ref{sec:blocks} reduces the problem to the three cases just considered. Since $N\le D_m$, every vector $z$ with the stabilizer property in Lemma~\ref{lem:span} satisfies
\[
                    D_z\le N\le D_m .
\]
Lemma~\ref{lem:project} gives equality throughout. Hence $N$ fixes $U$ pointwise. Coisotropy implies that $N$ fixes $L$ pointwise. Since $D$ was obtained by factoring out the pointwise centralizer of $L$, it follows that $N=1$.

Thus $S$ acts faithfully on $L_j$. In the first two cases the degree-five or degree-nine extension associated with $L_j$ contains a regular $S$-summand. This is immediate for $S=1$ and follows from \eqref{eq:cyclic} otherwise. In the third case the same argument on each plane gives a regular module for the group induced on it. Their external tensor product contains the regular module of the product of the two induced groups, whose restriction contains a regular $S$-module. Lemma~\ref{lem:distinguished} now gives a regular $D$-module, contradicting Lemma~\ref{lem:project}.
\end{proof}

This completes the deduction of the Main Theorem from Theorem~\ref{thm:local}.

\section{Proof of the multiplicity bound}\label{sec:estimates}

We return to the notation of Theorem~\ref{thm:local}. Thus $D$ acts faithfully on $V=T/Z(T)$, normalizes $Q$, and has order prime to $pq$. It suffices to show that $\omega$ contains $k=\min(p,q)$ copies of the regular character outside the three exceptions and has the stated multiplicities in the exceptional cases. Let $C=C_D(Q)$ and choose $U$ maximal among the abelian normal subgroups of $D$ contained in $C$. Then $S=Z(Q)U$ is an abelian normal subgroup of $QD$. Write
\[
 D_0=C_D(S),\qquad C_0=C\cap D_0,\qquad F=F(C_0).
\]

Since $q=2$, the group $D$ has odd order and is soluble by \cite{FT}. In particular $C_{C_0}(F)\le F$. We first bound the orders of the induced groups on the central quotients of $Q$ and $F$, then estimate the character on cosets of $U$.

\subsection{The central weights}\label{sec:weights}
The absolute $S$-weights form one orbit under Frobenius and inversion. Indeed, the sum of the weight spaces in such an orbit is rational and nondegenerate: Frobenius gives rationality, while inversion pairs the weight spaces under the alternating form. It is also $Q$-invariant because $S$ centralizes $Q$. More than one orbit would therefore give a proper orthogonal decomposition permuted by $D$. Frobenius and inversion preserve the kernel of a weight. Since $S$ acts faithfully on $V$, the common kernel is trivial, so every weight is faithful and $S$ is cyclic. Let $\nu$ be the number of distinct weights. Either $|S|=2$ and $\nu=1$, or $\nu=2v$ where $v$ is least positive with $p^v\equiv\pm1\pmod{|S|}$.

The action of $D$ on this orbit commutes with Frobenius and inversion. These two operations form a regular group of order $\nu$ on the orbit, and its centralizer in the symmetric group on the orbit is the same regular group. Moreover, an automorphism of the cyclic group $S$ that fixes a faithful weight is trivial. Hence the kernel of the action is $D_0$, and $D/D_0$ embeds in this group of order $\nu$ and acts freely on the weights.

Since $U\le Z(C_0)$, we have $U\le Z(F)$. If $H$ is a characteristic abelian subgroup of $F$, then $UH$ is an abelian normal subgroup of $D$ contained in $C$, since $U\le Z(F)$ and $F\trianglelefteq D$. Maximality of $U$ gives $H\le U$. Applying this first to $H=Z(F)$ gives $Z(F)=U$. If $F$ had class $c\ge3$, then $\gamma_{c-1}(F)$ would be characteristic and abelian, because
$[\gamma_{c-1}(F),\gamma_{c-1}(F)]\le\gamma_{2c-2}(F)=1$, but it would not be central since $[\gamma_{c-1}(F),F]=\gamma_c(F)\ne1$. Thus $F$ has class at most two.

Each Sylow $t$-subgroup $R$ of $F$ has elementary abelian central quotient. Suppose instead that $R/Z(R)$ has exponent $t^b$ with $b\ge2$. Then $[R,R]$ has exponent dividing $t^b$, because $[x,y]^{t^b}=[x^{t^b},y]=1$. The subgroup generated by the $t^{b-1}$-st powers is characteristic and noncentral, while
\[
 [x^{t^{b-1}},y^{t^{b-1}}]=[x,y]^{t^{2b-2}}=1.
\]
It is therefore abelian, contrary to the preceding paragraph. Thus $R/Z(R)$ is elementary abelian. For $Q$, expansion of $(xy)^4=1$ gives $[x,y]^6=1$. Since the commutators also have order dividing four, $[x,y]^2=1$, and hence $x^2\in Z(Q)$ for every $x\in Q$.

The radicals of the commutator forms on these central quotients are trivial. Since the quotients have prime exponent, their commutators lie in the subgroups of prime order in the respective cyclic centers. The forms are therefore nondegenerate alternating forms over the corresponding prime fields. Write
\[
                 d=q^a=\sqrt{|Q/Z(Q)|},\qquad e=\sqrt{|F/U|}.
\]
On each $S$-weight space the absolute constituents for $QF=Q\times F$ are all isomorphic of degree $de$. Indeed, let $\chi$ be the character of such a constituent, with faithful central character $\lambda$. For $x\notin Z(QF)$ choose $y\in QF$ with $[x,y]\ne1$. This commutator is central, so $\chi(x)=\chi(y^{-1}xy)=\lambda([x,y])\chi(x)$. As $\lambda([x,y])\ne1$, we obtain $\chi(x)=0$. The degree and uniqueness then follow from character orthogonality. As the weight spaces have equal dimension, $n=\nu dem$ for some positive integer $m$.

\subsection{A self-centralizing Fitting subgroup}\label{sec:self}

Conjugation induces embeddings
\[
D_0/C_0\hookrightarrow\operatorname{Sp}_{2a}(q),
\qquad
C_0/F\hookrightarrow\prod_{t^b\parallel e}\operatorname{Sp}_{2b}(t).
\]
Indeed, $D_0$ centralizes $Z(Q)$, and the automorphisms of $Q$ fixing both $Z(Q)$ and $Q/Z(Q)$ pointwise form a $q$-group. Since $D$ is a $q'$-group, the kernel of the first action centralizes $Q$ and is therefore $C_0$.

For each Sylow $t$-subgroup $R$ of $F$, an automorphism fixing $Z(R)$ and $R/Z(R)$ pointwise is inner. Such an automorphism has the form
\[
 x\longmapsto x f(xZ(R)),
\]
where $f$ is well defined because the automorphism fixes $Z(R)$ pointwise, and is a homomorphism because its values are central. Since $R/Z(R)$ has exponent $t$, the image of $f$ lies in the subgroup of order $t$ in the cyclic group $Z(R)$. The commutator form identifies $R/Z(R)$ with the full dual of this elementary abelian quotient, so there is $r\in R$ such that $f(xZ(R))=[x,r]$ for every $x\in R$. Thus conjugation by $r$ induces the given automorphism. If an element of $C_0$ belongs to the kernel of all the displayed symplectic actions, choose such an $r$ in each Sylow subgroup of $F$ and take their product. After multiplication by the inverse of this product, the element centralizes $F$. The kernel is consequently contained in $F C_{C_0}(F)=F$.

When $\nu=1$, the faithful weight is fixed by inversion, so $|S|=2$. Since $Q\cap D=1$ and $Z(Q)\ne1$, it follows that $q=2$ and $U=1$. The group $Q$ is extraspecial. Also $Z(F)=U$ gives $F=1$, and the self-centralizing hypothesis then gives $C_0=1$. Finally $D=D_0$ because $D/D_0$ embeds in a group of order $\nu$. Thus $D$ acts faithfully on $Q/Z(Q)$. We treat this case first. The order estimates in the proof will also be used when $\nu>1$.

\subsection{Homogeneous actions of extraspecial 2-groups}\label{sec:binary}

\begin{proposition}\label{prop:binary}
Let $Q$ be extraspecial of order $2^{1+2a}$, $a\ge1$, and let $p$ be an odd prime. Let $D$ be a group of order prime to $2p$ acting on $Q$ and faithfully on $Q/Z(Q)$. Suppose $Q\rtimes D$ acts on a symplectic $\mathbb F_p$-space $E$ as isometries, and $E$ is the sum of $m$ copies of the faithful irreducible $Q$-module of degree $2^a$. Write $n=2^a m$. Suppose also that $D$ acts on an extraspecial group $T$ with $T/Z(T)=E$, inducing the given action on $E$ and centralizing $Z(T)$.

Every extension to $T\rtimes D$ of an irreducible $T$-module with faithful central character contains at least two regular $D$-modules on restriction, except when
\[
(a,m,p,|D|)=(1,1,5,3)\quad\text{or}\quad(2,1,3,5).
\]
In each exception it contains exactly one.
\end{proposition}

\begin{proof}
Any two extensions differ by a linear character of $D$, and a linear twist of a regular module is regular. We may therefore use the determinant-one extension. Assume $D\ne1$, and write $d(x)=\operatorname{rank}_E(x-1)$ for $x\in D$ and $d_0=\min_{x\ne1}d(x)$. These ranks are even by coprimeness and symplecticity. The trace bound \eqref{eq:trace} gives, for the character $\omega$ of this extension on $D$ and every $\theta\in\operatorname{Irr}(D)$,
\[
\frac{\langle\omega,\theta\rangle_D}{\theta(1)}
\ge\frac{p^{n/2}}{|D|}
     \left(1-\sum_{1\ne x\in D}p^{-d(x)/2}\right).
\]
It therefore suffices to prove
\begin{equation}\label{eq:ranks}
(|D|-1)p^{-d_0/2}+2|D|p^{-n/2}\le1.
\end{equation}

\step{The order of $D$}
Consider the action on the $\mathbb F_2$-space $Q/Z(Q)$. Pair each non-self-dual irreducible summand with its dual. The trivial summands also occur in pairs since the fixed space is nondegenerate. Consider a nontrivial self-dual summand of dimension $2h$ or a pair of dimension $h+h$. The group $D$ is soluble by \cite{FT}. The degree $b$ of an absolutely irreducible constituent is odd, by ordinary lifting and divisibility of character degrees in soluble groups. A nontrivial absolute constituent cannot be self-dual, by the Frobenius--Schur indicator for groups of odd order. Thus, in the self-dual case, duality induces the unique involution in the cyclic permutation group generated by Frobenius on that orbit. In either case $b\mid h$.

Write $u=h/b$. The image on the summand or pair embeds, respectively, in
\[
\operatorname{GU}_b(2^u)\qquad\text{or}\qquad\operatorname{GL}_b(2^u),
\]
where $\operatorname{GU}$ denotes the group of isometries. Indeed Frobenius conjugates and duals have the same kernel. In the first case the constituent is defined over $\mathbb F_{2^{2u}}$ and conjugate duality gives an invariant nonsingular sesquilinear form. Its conjugate transpose is a scalar multiple of it by absolute irreducibility. This scalar has norm one, so the form can be rescaled to be Hermitian.

The odd parts of these two orders are
\[
\prod_{j=1}^b(2^{uj}-(-1)^j),\qquad
\prod_{j=1}^b(2^{uj}-1).
\]
Taking the maximum over odd $b\mid h$, then the largest product over partitions of $a$, gives the following bounds.
\begin{center}\small\begin{tabular}{@{}cccccccc@{}}\toprule
$h$ or $a$ & 1 & 2 & 3 & 4 & 5 & 6 & 7\\\midrule
One summand or pair & 3 & 5 & 81 & 17 & 40095 & 4875 & 325852065\\
All partitions & 3 & 9 & 81 & 243 & 40095 & 120285 & 325852065\\
\bottomrule\end{tabular}\end{center}
For $p=3$, omitting the $3$-parts before taking maxima gives $1,5,7,25,1085$ for $a=1,\ldots,5$. For all $a$ we also have $|D|\le|\operatorname{Sp}_{2a}(2)|_{\rm odd}<2^{a(a+1)}$.

For $a\le5$ the maxima in the second row come, respectively, from the partitions
\[
 1,\quad 1+1,\quad 3,\quad 3+1,\quad 5.
\]
After the $3$-parts are omitted they come from
\[
 1,\quad 2,\quad 3,\quad 2+2,\quad 5.
\]
Thus the five bounds used below follow directly from the displayed order formulas. The appendix also verifies the bounds by considering every odd divisor $b\mid h$ and every relevant partition.

\step{Dimensions of fixed spaces}
Since $\operatorname{rank}_E(x^i-1)\le\operatorname{rank}_E(x-1)$ for every positive integer $i$, we may take $x$ of odd prime order $r$. Write $2j=\operatorname{rank}_{Q/Z(Q)}(x-1)$. On the faithful irreducible $Q$-module an intertwiner of order $r$ has absolute trace at most $2^{a-j}$ at every nonidentity power, by the endomorphism basis in Section~\ref{sec:symp}. Here we lift $Q\langle x\rangle$ to ordinary characteristic, since $p\nmid |Q||D|$. The trace on the multiplicity space has absolute value at most $m$. Averaging over $\langle x\rangle$ gives
\[
d(x)\ge n\frac{r-1}{r}(1-2^{-j})\ge n/3.
\]
If $j\ge2$ this is at least $n/2$. For $j=1$ we have $r=3$ by the order of $\operatorname{Sp}_2(2)$. If also $m=1$, decompose $Q/Z(Q)$ into the fixed space and the moved plane. By coprimeness $x$ centralizes the preimage of the fixed space. In the tensor decomposition of the irreducible module it therefore acts on the degree-two factor from the plane. This action is nonscalar and its two distinct eigenvalues must be reciprocal by symplecticity on $E$. Neither is one, so $d(x)=n$.

Consequently $d_0/2\ge\lceil 2^a/4\rceil$ for every $m$, since $m\ge2$ gives $d_0\ge2^{a+1}/3$. For $a\ge8$ this proves \eqref{eq:ranks} by
\[
3\cdot2^{a(a+1)}<3^{2^{a-2}},
\]
which holds at $a=8$ and then by induction. For $a=6,7$ the last two entries of the table give $3|D|<3^{2^{a-2}}$ as well. For $a=4,5$ the left side of \eqref{eq:ranks} is bounded above by the corresponding entry below, each less than one.
\[
\begin{array}{c|cc}
&a=4&a=5\\ \hline
p=3 &24/3^4+50/3^8&1084/3^8+2170/3^{16}\\
p\ge5&242/5^4+486/5^8&40094/5^8+80190/5^{16}.
\end{array}
\]

\step{The small dimensions}
If $a=1$, then $|D|=3$ and $p\ge5$. For $m\ge2$ use \eqref{eq:ranks} with $d_0\ge2$, $n\ge4$. For $m=1$ the cyclic calculation of Section~\ref{sec:symp} gives the stated exception at $p=5$.

If $a=2$ and $m\ge2$, use $d_0\ge4$, $n\ge8$ and $|D|\le9$, or $|D|\le5$ for $p=3$. When $m=1$, $Q$ must have minus type. Indeed in the central product description of $Q$ the dihedral and quaternion factors have irreducible representations preserving, respectively, symmetric and alternating forms, unique up to scalar. Their tensor product is alternating precisely for an odd number of quaternion factors. Since $D$ preserves the quadratic form induced by squaring, $|D|$ divides the odd part $15$ of $|\operatorname{O}_4^-(2)|$. The bound $|D|\le9$ leaves $3$ and $5$. For $|D|=3$ we have $p\ge5$ and \eqref{eq:ranks} holds with $d_0\ge2$. For $|D|=5$ the rank bound gives $d_0\ge4(4/5)(3/4)>2$, hence $d_0=4$. The cyclic calculation gives the second exception at $p=3$.

Let $a=3$. If $p=3$, use $|D|\le7$, $d_0\ge4$ and $n\ge8$. If $p\ge5$ and $m\ge2$, use $|D|\le81$, $d_0\ge6$ and $n\ge16$. For $p\ge5$ and $m=1$, \eqref{eq:ranks} holds for $|D|\le21$ since $d_0\ge4$. The only remaining orders are $27$ and $81$. Indeed for a proper partition of three the order divides $27$ or $15$, and for a single summand or pair it divides $81$, $21$, $9$ or $7$.

\step{The groups of orders $27$ and $81$}
On $Q/Z(Q)$ the image of $D$ lies in a Sylow $3$-subgroup
$C_3^3\rtimes C_3$ of $\operatorname{Sp}_6(2)$, acting on three
orthogonal planes. We use this larger group only to bound the numbers
of elements of each kind in $D$.

For an element $x$ of order three write
$2j=\operatorname{rank}_{Q/Z(Q)}(x-1)$. The base group has $6$, $12$
and $8$ elements with $j=1,2,3$, respectively. Outside the base,
$18$ elements have order three and fix a plane, whereas $36$ have
order nine and their cubes rotate all three planes. Every nonidentity
power of an element of order nine acts without nonzero fixed vectors
on $Q/Z(Q)$. Its absolute trace on the ordinary lift of the
eight-dimensional space $E$ is at most one by the endomorphism basis
argument. Averaging over its cyclic group gives fixed dimension less
than two, hence zero by symplecticity.

The ranks on $E$ are eight when $j=1$, at least four when $j=2$, and
at least six when $j=3$. When the rank is four, the determinant-one
extension has value $p^2$: the fixed space contributes $p^2$, and the
moved space contributes $1$ by \eqref{eq:cyclic}, since
$p^2\equiv1\pmod3$. If $\rho\in\operatorname{Irr}(D)$ and $x$ has
order three, then
$\operatorname{Re}\rho(x)\ge-\rho(1)/2$. The $30$ possible rank-four
terms therefore contribute at least $-15p^2\rho(1)$. The rank-six
and remaining terms contribute at least $-8p\rho(1)$ and
$-42\rho(1)$, respectively. Consequently
\[
 \frac{\langle\omega,\rho\rangle_D}{\rho(1)}
 \ge\frac{p^4-42-15p^2-8p}{|D|}
 \ge\frac{168}{81}>2.
\]
The numerator is increasing for $p\ge5$. This proves the proposition
without enlarging the operator group.
\end{proof}

\subsection{Character bounds on scalar cosets}\label{sec:scalarcosets}

Proposition~\ref{prop:binary} leaves only the exact multiplicities in two cases when $\nu=1$. In these cases we have $\operatorname{ord}_3(5)=2$ and $\operatorname{ord}_5(3)=4$, respectively. Thus every nonidentity element acts without nonzero fixed vectors on $V$. The determinant-one extension affords twice the regular character minus the trivial character by Section~\ref{sec:symp}.

Assume now $\nu=2v$. Define
\[
z=n/2=vdem,\qquad w=p^v,\qquad
u_*=(w\pm1)_{(pq)'},\qquad J=(2v)_{(pq)'},
\]
where we choose the sign so that $|S|\mid w\pm1$. Then $|U|\mid u_*$ and $[D:D_0]\mid J$. In particular $|U|\le u_*\le(w+1)/q\le w$. By \eqref{eq:criterion} it suffices to show that
\[
\Sigma+k|D|\le p^z,\qquad
\Sigma=\sum_{1\ne g\in D}p^{\dim C_V(g)/2}.
\]
We estimate the sum over each coset of $U$ in $D_0$ and treat the elements outside $D_0$ separately.

\step{Orders of the quotients}
By the embeddings in Section~\ref{sec:self}, we have $[D_0:C_0]\le S_1$ and $[C_0:F]\le Y$, where
\[
S_1=|\operatorname{Sp}_{2a}(q)|_{(pq)'},\qquad
P=\prod_{t^b\parallel e}|\operatorname{Sp}_{2b}(t)|,\qquad
Y=P_{(pq)'}.
\]
We initially use these bounds and then make the following refinements.
\begin{itemize}
\item For $q=2$ and $1\le a\le5$, take the smaller of $S_1$ and the corresponding order bound in Section~\ref{sec:binary}, namely $3,9,81,243,40095$, or $1,5,7,25,1085$ when $p=3$.
\item If $e=t^b>1$ then $O_t(C_0/F)=1$. Indeed its preimage modulo the central subgroup $O_{t'}(U)$ is a $t$-group. The preimage is therefore nilpotent and normal in $C_0$, hence contained in $F$. For $q=2$ and either $e=3$ or $(e,p)=(9,5)$, the symplectic orders show that $C_0/F$ is a $3$-group, hence trivial. We therefore replace the bound $Y$ by $1$. If $(q,e,p)=(2,9,7)$, only the primes $3,5$ remain and the $5$-part is at most five. The action on the cosets of a Sylow $3$-subgroup is faithful since $O_3(C_0/F)=1$. Its degree is at most five. A nontrivial image has order five or fifteen by odd order and divisibility by $5!$. Order fifteen is impossible since such a group has a normal Sylow $3$-subgroup. Hence in this case we replace $Y$ by $\min\{Y,5\}$.
\end{itemize}
With these bounds let $R=e^2Y$ and $B=S_1R$. Then $[C_0:U]\le R$ and $[D_0:U]\le B$.

\step{Cosets of $U$ in $D_0$}
For $g\in D_0$ write $j_h=\dim C_V(h)/2$ for $h\in gU$. Each $j_h$ is an integer and
\[
\sum_{h\in gU} j_h\le z.
\]
Indeed on each $S$-weight space the elements of $U$ act by distinct scalars, so the fixed spaces of the different $h$ belong to distinct eigenspaces of $g$.

If $j_h\le z-r$ with $0\le r\le z/2$, convexity gives
\[
\sum_{h\in gU}p^{j_h}\le c(r)=p^{z-r}+p^r+u_*-2.
\]
Indeed, allowing real exponents and adjoining zeros if necessary, the sum of $p^{j_h}-1$ under the stated restrictions is maximized when the exponents are $z-r,r,0,\ldots,0$. Adding $|U|\le u_*$ gives the inequality. Since $z=v2^aem$ is even, we may take
\[
            H=c(\lceil z/3\rceil),\qquad A_0=c(\lceil z/4\rceil),
            \qquad T_0=c(z/2).
\]

On each $S$-weight space, $g$ acts as a tensor of intertwiners on the irreducible $Q$- and $F$-modules and an operator on the multiplicity space. For a semisimple tensor product the proportion of any eigenspace is at most the largest such proportion on any specified factor. We can compute these proportions in ordinary characteristic by lifting the $p'$-group $QF\langle g\rangle$.

We use the same cyclic estimate in all three cases. If an intertwiner has projective order $s$, scale it to order $s$. If every nonidentity power has normalized absolute trace at most $\alpha$, Fourier inversion bounds every eigenspace proportion by
\[
                         \frac{1+(s-1)\alpha}{s}.
\]

\begin{itemize}
\item If $g\in D_0\setminus C_0$, let $s$ be the order of its action on $Q/Z(Q)$. The intertwiner on the $Q$-factor has projective order $s$ by the $q'$-condition. Each nonidentity power has a fixed space of codimension at least two on $Q/Z(Q)$, so its normalized absolute trace is at most $1/q$ by Section~\ref{sec:symp}. The displayed bound is at most $2/3$: indeed $s$ is odd and at least three. Thus the coset contributes at most $H$.
\item If $g\in F\setminus U$, each nonidentity projective power on the $F$-factor is noncentral and has trace zero by scalar conjugation. Its eigenvalues therefore have equal multiplicity, each at most half the degree. The coset contributes at most $T_0$.
\item If $g\in C_0\setminus F$, we show that $\dim C_V(g)\le3n/4$. Take a power of prime order $r$, which can only enlarge the fixed space. If this power belongs to $F\setminus U$, the previous case applies. If it belongs to $U$, it is a nonidentity scalar on each weight space by faithfulness, so its fixed space is zero. Otherwise it acts with order $r$ on the central quotient of some Sylow $t$-subgroup of $F$. Scale the corresponding intertwiner to have order $r$. For $r\ne t$ the first argument bounds the proportion by $2/3$. For $r=t\ge3$, a nonidentity power fixes at most a fraction $1/r$ of the central quotient. The endomorphism basis therefore bounds the normalized absolute trace by $1/\sqrt r$, even if the action has rank one. The assertion follows since $(1+(r-1)/\sqrt r)/r\le3/4$.

Thus the coset contributes at most $A_0$.

\end{itemize}

The action of $D/D_0$ on the $S$-weights is free. Hence an element outside $D_0$ has cycles of length equal to the order of its nonidentity image. Since $D$ has odd order this length is at least $j=3$. A fixed vector is determined by one coordinate per cycle, so its fixed-space dimension is at most $n/j$. It is even, and therefore its half-dimension is at most $\lfloor z/j\rfloor$. Since at most $(S_1-1)R=B-R$ cosets lie in $D_0\setminus C_0$, we obtain
\[
\begin{aligned}
\Sigma\le{}&u_*-1+(B-R)H+(R-e^2)A_0+(e^2-1)T_0\\
           &{}+(J-1)Bu_*\,p^{\lfloor z/j\rfloor}.
\end{aligned}
\]

\step{Bounds for the parameters}
Let $M=de$, $B_0=e^2P\prod_{i=1}^a(q^{2i}-1)$ and $L=\log_2 M$. Writing $x=\log_2 d$ and $y=\log_2 e$, the symplectic orders give
\[
 B\le B_0,\qquad \log_2 B_0\le x^2+x+2y^2+3y.
\]
Indeed, $\log_2 q\ge1$. Write $e=\prod_i t_i^{b_i}$ with the $t_i$ distinct primes and let $y_i=b_i\log_2 t_i$. Then $\sum_i y_i=y$, so $\sum_i y_i^2\le y^2$. If $e>1$, then $1\le x\le L-1$ and $y=L-x$. By convexity the right side is at most $2L^2-L+1$. Also every prime dividing $e$ divides $|U|$, so $q\operatorname{rad}(e)\mid |S|\mid w\pm1$, where $\operatorname{rad}(e)$ is the product of the distinct prime divisors of $e$. Hence $w\ge5$. Every nonidentity element moves at least $n/4$ dimensions. If $e=1$, then $F=U$ and $C_0=U$ by self-centralization. Every nonidentity element now moves at least $n/3$ dimensions, by the preceding rank estimates.

Since $|D|\le2vB_0w$, $k\le M$ and $v\le w$, it follows for $M\ge256$ that
\[
\frac{\Sigma+k|D|}{p^z}
\le
\begin{cases}
 (2+2M)2^{2L^2-L+1}5^{2-M/4}, & e>1,\\
 (2+2M)2^{L^2+L}2^{2-M/3}, & e=1.
\end{cases}
\]
At $M=256$ the two bounds are
\[
 \frac{514\cdot2^{121}}{5^{62}}<1,
 \qquad
 514\cdot2^{-34/3}<1;
\]
the first inequality follows from $514<2^{10}$ and $\log_2 5>9/4$, and the second from $514<2^{10}$. For monotonicity, the two logarithmic derivatives are
\[
 \frac1{M+1}+\frac{4L-1}{M}-\frac{\ln5}{4},
 \qquad
 \frac1{M+1}+\frac{2L+1}{M}-\frac{\ln2}{3}.
\]
For $M\ge256$, the positive parts are less than $33/256$ and at most $18/256$, respectively, because $L/M$ is decreasing. The negative terms are greater than $1/4$ and $1/6$ in absolute value. Thus both derivatives are negative, and the two bounds remain less than one.

For $M<256$, the estimate $j_h\le3z/4$ on a coset outside $U$ in $D_0$ gives
$p^{j_h}-1\le(4j_h/3z)(p^{3z/4}-1)$ by convexity. Summing over the coset and using $\sum j_h\le z$ gives a contribution at most $2p^{-z/4}+u_*p^{-z}$ after division by $p^z$. Since $k=2$, $J\le2v$ and $z\ge vM$, we obtain
\[
\frac{\Sigma+2|D|}{p^z}
\le B_0\big(2w^{-M/4}+(1+4v)w^{1-M}+2v w^{1-2M/3}\big)
\le (3+6v)B_0 w^{-b/12},
\]
where $b=\min(3M,8M-12)\ge4$. Hence we need consider only
\[
             p^{vb}\le ((3+6v)B_0)^{12}.
\]
Replacing $p$ by $2$ gives a finite bound on $v$. Indeed for $v\ge4$ increasing $v$ by one multiplies the left side by at least $16$ and the right side by less than $(5/4)^{12}<16$. For each such $v$ the same inequality bounds $p$.

The normalized coset bound decreases weakly with $m$. For each of the three choices of $r$ defining $H,A_0,T_0$, both $r$ and $z-r$ are nondecreasing in $m$. With $x=p^{-r}$ and $y=p^{-(z-r)}$ we have
$c(r)/p^z=x+y-xy+(u_*-1)xy$, a nondecreasing function of each variable on $[0,1]^2$. The other normalized terms are also nonincreasing in $m$.

The case $M=2$ admits a uniform calculation and need not be enumerated. Here $q=2$, $a=1$, $e=1$, $R=1$, $B\le3$, and $B=1$ if $p=3$. By the preceding monotonicity we may assume that $m=1$. Let
\[
 r=\lceil2v/3\rceil,\qquad s=2v-r,
 \qquad h=\lfloor2v/3\rfloor,
\]
and let $\Phi$ denote $(\Sigma+2|D|)/p^{2v}$. Since $J\le v$ and $u_*\le(p^v+1)/2$, the coset estimate gives, for $p\ge5$,
\begin{equation}\label{eq:M2bound}
 \Phi\le
 \frac{(6v+3)u_*+2p^s+2p^r+3(v-1)u_*p^h}{p^{2v}}.
\end{equation}
If $v=1$, then $J=1$ and the numerator is at most
$9u_*+4p-5$. For $p\ge11$ this is at most $(17p-1)/2<p^2$. For $p=5,7$, the possible values of $u_*$ are $1$ and $3$; the bound is less than one except when
\[
 (p,q,a,e,v,u_*)=(5,2,1,1,1,3),\quad(7,2,1,1,1,3).
\]
If $v=2$, the numerator is at most $9u_*+4p^2-5\le(17p^2-1)/2<p^4$. If $v\ge3$, then $u_*/p^v\le13/25$, and \eqref{eq:M2bound} yields
\[
 \Phi\le \frac{13(6v+3)}{25p^v}
       +\frac4{p^{\lceil2v/3\rceil}}
       +\frac{39(v-1)}{25p^{\lceil v/3\rceil}}
 \le\frac{2723}{3125}<1.
\]
The first two terms decrease with $p$ and $v$. On the block $3k-2\le v\le3k$, the last is largest at $v=3k$, and $(3k-1)/5^k$ decreases with $k$. Thus the displayed upper bound is largest when $p=5$ and $v=3$. When $p=3$, we use $B=1$ instead. For $v\ge3$ this gives
\[
 \Phi\le \frac{14(1+2v)}{27\cdot3^v}
       +\frac{14(v-1)}{27\cdot3^{\lceil v/3\rceil}}
 \le\frac{350}{729}<1;
\]
the same block-endpoint comparison gives the maximum at $v=3$, while $v=1,2$ are immediate.

For the two displayed tuples the respective exact bounds at $m=2$ are $122/625$ and $218/2401$. Thus only $m=1$ remains in those cases. For $2<M<256$, the divisibility conditions in Appendix~\ref{sec:appendix} and the preliminary estimate leave $454$ tuples $(p,q,a,e,v,u_*)$, all of which satisfy the required inequality at $m=1$. Appendix~\ref{sec:appendix} gives the details of this reduced calculation.

\step{The two remaining cases}

Here $u_*=3$ and $D=D_0$ by odd order. Since $e=1$ and $C_{C_0}(F)\le F$, we have $C=C_0=F=U$. Thus $|D/U|\le3$. The sign giving $u_*=3$ yields $w\pm1=6$ for both primes. As $|S|>2$ and $|S|\mid6$, we have $|Z(Q)|=2$ and $|U|=3$. The other sign gives $u_*=1$ and was already covered by the estimate.

If $D=U$, apply the cyclic calculation of Section~\ref{sec:symp}. Otherwise $D$ has order nine. It cannot be cyclic since $\operatorname{ord}_9(5)=6$ and $\operatorname{ord}_9(7)=3$, with inverse characters in distinct Frobenius orbits for $7$. A faithful symplectic representation of $C_9$ would therefore have dimension at least six. Hence $D=C_3^2$. The group $Q$ has order eight and admits an automorphism of order three, so it is quaternion. This also identifies $Q$ in the two-dimensional exception with $\nu=1$.

The faithful symplectic action of $D$ in dimension four has two independent inverse pairs of characters, each pair defining a symplectic plane over the prime field. By Section~\ref{sec:symp} the determinant-one extension is the tensor of the plane extensions. Each plane affords twice the regular character of $C_3$ minus the trivial character for $p=5$, and twice the regular character plus the trivial character for $p=7$. The multiplicities on the two tensor factors are $(1,2,2)$ for $p=5$ and $(3,2,2)$ for $p=7$. Their products are therefore $1,2,4$ and $9,6,4$, according as zero, one or two component characters are nontrivial. Thus the first action contains exactly one regular $D$-module and has the exceptional multiplicities in Theorem~\ref{thm:local}, whereas the second contains four regular $D$-modules.

This proves Theorem~\ref{thm:local} and completes the proof of the Main Theorem. \qed

\appendix
\section{Verification of the numerical inequalities}\label{sec:appendix}
The accompanying file \texttt{Fitting\_height\_H20\_checks.py} uses only integer and rational arithmetic and the Python standard library. Run \texttt{python3 Fitting\_height\_H20\_checks.py} with assertions enabled. The program also checks the small degree-nine estimates in Section~\ref{sec:higher}. The other calculations verify the order estimates in Section~\ref{sec:binary} and the endpoint inequalities in Section~\ref{sec:scalarcosets}.

For each even $M$ from $4$ through $254$, take $d$ to be its full $2$-part and $e=M/d$. For each $v$ satisfying the preliminary bound with $p$ replaced by $2$, enumerate the allowed odd primes $p$ and both signs. Discard a sign unless $2\operatorname{rad}(e)\mid p^v\pm1$. Let $s$ be the product of $u_*$ and the full allowed central factor, namely $4$ if $4\mid p^v\pm1$ and $2$ otherwise. Discard $s\le2$ and any $s$ with $p^i\equiv\pm1\pmod{s}$ for some $0<i<v$. This is necessary because $|S|\mid s$ and $v$ is minimal for $|S|$. For each remaining tuple evaluate the coset bound in Section~\ref{sec:scalarcosets} at $m=1$. The program verifies the endpoint inequalities in the uniform $M=2$ argument separately and prints the $454$ distinct tuples together with the exact $m=2$ bounds for the two exceptional $M=2$ tuples.

\step{Acknowledgments}
AI tools were used for mathematical exploration and editorial assistance. The authors are responsible for the contents of this paper.

\renewcommand{\bibliofont}{\footnotesize\setlength{\baselineskip}{11pt}}

\end{document}